\documentclass[12pt,a4paper]{amsart}

\makeatletter
\long\def\unmarkedfootnote#1{{\long\def\@makefntext##1{##1}\footnotetext{#1}}}
\makeatother

\usepackage{amsmath,amssymb}
\usepackage{enumerate,amssymb}
\usepackage{pgf,tikz,pgfplots}
 \usepackage{tikz,pgfplots}
\pgfplotsset{compat=1.15}
\usepackage{mathrsfs}
\usepackage{color}
\usepackage{enumitem}

\usepackage[T1]{fontenc}
\usepackage[margin=1 in]{geometry}

\usepackage{lmodern,microtype}
\usepackage{amsmath,amssymb,amsthm,mathtools}
\usepackage{enumitem}
\usepackage{tikz}
\usetikzlibrary{arrows.meta,decorations.markings,patterns}
\usepackage{graphicx}

\theoremstyle{plain}
\newtheorem{thm}{Theorem}[section]

\newtheorem{lemma}[thm]{Lemma}

\newtheorem{prop}[thm]{Proposition}
\newtoks\prt
\newtheorem{proclaim}[thm]{\the\prt}
\theoremstyle{definition}

\newtheorem{remark}[thm]{Remark}

\newtheorem{definition}[thm]{Definition}

\def\eqn#1$$#2$${\begin{equation}\label#1#2\end{equation}}

\numberwithin{equation}{section}

\def\a{\widetilde{a}}

\def\dd{\,\mathrm{d}}

\def\e{{\bf e}_1}
\def\epsilon{\varepsilon}
\def\en{\mathbb N}
\def\er{\mathbb R}

\def\im{\operatorname{im}}
\def\J{\mathcal{J}}

\def\mir1{\mathcal L_1}

\def\oint{-\hskip -13pt \int}

\def\osc{\operatorname{osc}}

\def\phi{\varphi}

\def\Q{\mathcal{Q}}

\def\rn{\mathbb R^n}

\def\x{\widetilde{x}}

\newcommand{\C}{\mathcal C}
\newcommand{\R}{\mathbb R}
\newcommand{\LL}{\mathcal L}

\newcommand{\dist}{\operatorname{dist}}

\newcommand{\wind}{\operatorname{wind}}

\newtoks\by
\newtoks\paper
\newtoks\book
\newtoks\jour
\newtoks\yr
\newtoks\pages
\newtoks\vol
\newtoks\publ
\def\ota{{\hbox\vol{???}}}
\def\cLear{\by=\ota\paper=\ota\book=\ota\jour=\ota\yr=\ota
\pages=\ota\vol=\ota\publ=\ota}
\def\endpaper{\the\by, {\the\paper},
\textit{\the\jour} \textbf{\the\vol} (\the\yr), \the\pages.\cLear}
\def\endbook{\the\by, \textit{\the\book}, \the\publ.\cLear}
\def\endprep{\the\by, \textit{\the\paper}, \the\jour.\cLear}
\def\endyearprep{\the\by, \textit{\the\paper}, \the\jour, (\the\yr).\cLear}
\def\name#1#2{#2 #1}
\def\nom{ \rm no. }

\title{$(INV)$ condition in fractional Sobolev spaces}

\author{$^1$Stanislav Hencl}

\author{$^2$Jianpeng Li}

\author{$^3$Jarom\'ir Mielec}

\author{$^4$Zheng Zhu}

\address{$^{1,3}$Department of Mathematical Analysis, Charles University,
	So\-ko\-lovsk\'a 83, 186~00 Prague 8, Czech Republic}
	
\address{$^{2,4}$School of Mathematical science, 
         Beihang University, 
        Changping District Shahe Higher Education Park South Third Street No. 9, 
        Beijing 102206,
        P. R. China}

\email{\tt $^1$hencl@karlin.mff.cuni.cz, $^2$li\_jp@buaa.edu.cn, $^3$mielec@karlin.mff.cuni.cz, $^4$zhzhu@buaa.edu.cn}

\thanks{$^1$ was supported by the grant GA\v{C}R P201/24-10505S. $^3$ was supported by the grant GA\v{C}R P201/24-10505S and by Charles University Research Centre program No. UNCE/24/SCI/005.
This work was partially supported by the Simons Foundation grant (award no. SFI-MPS-T-Institutes-00010825) and from State Treasury funds as part of a task commissioned by the Minister of Science and Higher Education under the project “Organization of the Simons Semesters at the Banach Center - New Energies in 2026-2028” (agreement no. MNiSW/2025/DAP/491).}

\date{\today}

\begin{document}

\begin{abstract} 
We develop the theory of $(INV)$ mappings in the context of fractional Sobolev spaces $W^{s,p}$, $sp>n-1$. 
We show that such mappings with positive distributional Jacobian $\J_f$ are injective a.e. both in the domain and in the target. For the proof we develop a novel weak change of variables formula with 
$\J_f\geq 0$ which works for $s>1-\frac{1}{n}$ and $p\geq n$.
\end{abstract}

\maketitle

\section{Introduction}
In this paper we develop the theory of $(INV)$ mappings in the context of Fractional Elasticity, i.e. in the context of fractional Sobolev spaces $W^{s,p}$. Informally, the (INV) condition ensures that a.e. cuboid $Q$ is mapped inside the image of its boundary $f(\partial Q)$  while the complement $\Omega\setminus \overline{Q}$ is mapped outside of $f(\partial Q)$ (see Preliminaries for the formal definition). Note that in previous papers authors usually {used} balls and not cuboids in the definition but this does not seem to be important and it is easier to cover sets by disjoint cuboids for us. 

Nonlocal models of elasticity have received considerable attention,
particularly following Silling's introduction of peridynamics \cite{Si}.
An important class of these models replaces the classical deformation
gradient by a fractional or nonlocal gradient, allowing the energy
to account for interactions between points at a finite distance.
Analytical foundations for variational problems involving fractional
gradients were developed by Shieh and Spector \cite{ShSp15}, while
an invariance-based characterization of fractional differential
operators was given by \v{S}ilhav\'y \cite{Sil20}.
Existence results for polyconvex energies in fractional and nonlocal
hyperelasticity were established in \cite{BCM,BCM2}.
Quasiconvexity, lower semicontinuity and relaxation were studied
in \cite{KS}, and a variational theory for finite-horizon fractional
gradients, including relaxation and homogenization, was developed
in \cite{CKS23}. Connections with classical elasticity through
localization and $\Gamma$-convergence were investigated
in \cite{BCMGamma21,CKS25}. 
These developments motivate the study
of geometric admissibility conditions, including noninterpenetration
of matter, for deformations with fractional Sobolev regularity.

The theory of (INV) mappings in the Sobolev setting was pioneered by M\"uller and Spector in \cite{MS} and Šverák~\cite{Sv} and it is used as a model of Nonlinear Elasticity which allows for cavitations. This theory was extended by many authors and it is very rich now see e.g. \cite{BHMC, BHMCR2, CDL, DHM, DPP, DHO, HMC, HMC2, HeMo11, K, MST,SwaZie2002,SwaZie2004,T}.  

Our main result is the injectivity of such mappings in $W^{s,p}$ which is crucial in models of elasticity as it corresponds to the physical principle of ``noninterpenetration of matter". 
So far there are only a few results about injectivity in Fractional Elasticity, see Schikorra and Scott \cite{SS} and Hencl, Mielec and Mohanta \cite{HMM}. To prevent some simple folding examples we need to assume that our mapping does not change the orientation. In the classical Sobolev theory one assumes that $J_f>0$ a.e. 
but there is no reasonable pointwise variant of the derivative which could be used in fractional Sobolev spaces. Instead we use the idea of distributional Jacobian introduced by Brezis and Nguyen \cite{BN}. They showed that in fractional order Sobolev spaces $W^{\frac{n-1}{n},n}$ we can define the distributional Jacobian as 
\eqn{distrjac}
$$
\J_f(\phi)=\lim_{k\to\infty}\int_{\Omega} J_{f_k}(x)\phi(x)\; dx\text{ for every }\phi\in C_c^1(\Omega),  
$$
where $f_k$ are smooth approximations of $f$ in $W^{\frac{n-1}{n},n}$.
We assume that $\J_f>0$, i.e. for every smooth $\varphi>0$ we have $\J_f(\varphi)>0$, and as it is a nonnegative distribution we can represent $\J_f$ as a nonnegative measure. 

Our first result is the following 
\prt{Theorem}
\begin{proclaim}\label{main}
Let $n\geq 2$, $s\in(\frac{n-1}{n},1)$, $p\in (1,\infty)$  and $\Omega\subset\rn$ be a bounded domain. 
Assume that $f\in W^{s,p}(\Omega,\rn)$ with $sp>n-1$ satisfies  $(INV)$. 
Then $f$ is injective a.e. in the target, i.e. for a.e. $y\in \rn$ there is at most one $x\in \Omega$ with $f(x)=y$. 

Assume, moreover, that $p\geq n$, $\J_f\geq 0$, $f$ satisfies a stronger assumption $(INV_D)$ and that the absolutely continuous part of Jacobian satisfies $(\J_f)_a>0$ a.e. Then $f$ is injective a.e. in the domain, i.e. there is a null set $N\subset\Omega$ such that $f|_{\Omega\setminus N}$ is injective. 
\end{proclaim}

Note that the assumption $sp>n-1$ is redundant as it follows from the assumptions on $s$ and $p$. Nonetheless we use this assumption throughout the whole paper to emphasize it. 

The stronger $(INV_D)$ means that $f$ satisfies the $(INV)$ condition and that for a.e. cuboid $Q$ the degree of $f(\partial Q)$ could be only $0$ or $1$ (see Preliminaries). 
In the Sobolev setting the condition $J_f>0$ a.e. and $(INV)$ imply that $f$ satisfies $(INV_D)$ (see \cite[Lemma 3.5]{MS}) but in the context of fractional Sobolev spaces this is more complicated and it fails in general, see Theorem \ref{thm:counterexample}. For example $J_f>0$ a.e. in the Sobolev setting implies that preimages of null sets are null sets but this can fail assuming only $\mathcal{J}_f>0$ in our setting, see Remark \ref{ninverse}. 
Both conditions $(INV)$ and $(INV_D)$ are closed under weak (sequential) convergence so they are eligible classes for direct method in Calculus of Variations. 



To prove the second part of Theorem \ref{main} we need our second result which is some weak version of  change of variables formula which might be of independent interest as we are not using $(INV)$ condition here. 
Note that some version of change of variables was shown in \cite{HMM} under the assumption $s>\frac{n}{n+1}$ using the techniques of \cite{LS}. Our assumption $s>\frac{n-1}{n}$ is sharp as the distributional Jacobian is not defined for $s<\frac{n-1}{n}$ (see \cite{BN}) and our proof is using novel ideas. 

\prt{Theorem}
\begin{proclaim}\label{changevar}
Let $\Omega\subset \rn$ be a domain, $1-\frac{1}{n}<s<1$ and $p\in[n,\infty)$.  
Assume that $f\in W^{s,p}(\Omega,\rn)$ with $sp>n-1$ satisfies $\J_f\geq 0$. 
Then for a.e. ball $B\subset\subset \Omega$ (or for a.e. cuboid $Q\subset\subset\Omega$) we have
\eqn{aimhelp}
$$
\mathcal J_f(B)=\int_{\mathbb R^n}\deg(f, B, y)dy.
$$
\end{proclaim}

For another change of variables formula in fractional Sobolev spaces see Gladbach and Olbermann \cite{GO} and for change of variables for H\"older continuous mappings see Hajlasz, Mirra and Schikorra \cite{HMS}. Let us also note some estimates of the degree for mappings in fractional Sobolev spaces were done by Bourgain, Brezis and Mironescu in \cite{BBM} but those results are for mappings with values in a given sphere so they are different from our results.  

In the last section we apply our results to show the existence of energy minimizers in the class of $(INV_D)$ mappings with $\J_f> 0$ similarly as in M\"uller and Spector \cite{MS}. 
Instead of the energy $\int \varphi(J_f)$ from the Sobolev setting we use energy $\int \varphi((\J_f)_a)$, i.e. we work with the absolutely continuous part of the distributional Jacobian. We penalize the measure of the created surface similarly as in \cite{MS} by adding the perimeter of the image $\operatorname{Per}(f(\Omega\setminus N_f))$, where $N_f$ is the well-chosen set so that $f|_{\Omega\setminus N_f}$ is injective and satisfies the Lusin $(N)$ condition. 





\section{Preliminaries} 

By $Q(x,r)$ we denote a cube in $\rn$ with center $x$ and sidelength $2r$. 

We write $A\subset\subset\Omega$ to denote that $\overline{A}\subset\Omega$. 


We have a standard change of variables via the topological degree. For the introduction to the topological degree see e.g. \cite{FG}. 

\prt{Theorem}
\begin{proclaim}\label{var}
Let $n\geq 2$ and $\Omega\subset\rn$ be an open set with $|\partial \Omega|=0$. Assume that $f\in C^1(\Omega,\rn)$. Further assume that {$G\subset\subset\Omega$} is a bounded open set. Then 
$$
\int_{G} J_f(x)\; dx=\int_{\rn}\deg(f,G,y)\; dy.
$$
\end{proclaim}

\subsection{Properties of functions in fractional Sobolev spaces} 

Let $s\in(0,1)$ and $p\geq 1$. For $f\in W^{s,p}$ we often work with the seminorm
$$
[f]_{W^{s,p}(\Omega)}=\Bigl(\int_{\Omega}\int_{\Omega}\frac{|f(x)-f(y)|^p}{|x-y|^{n+sp}}\; dx\; dy\Bigr)^{\frac{1}{p}}.
$$

It is well-known that $W^{1-\frac{1}{n},n}$ is exactly the trace space of $W^{1,n}$ (see e.g. \cite{BBM}).

\prt{Theorem}
\begin{proclaim}\label{trace}
	Let $B(0,1)\subset \rn$ and let $f\in W^{1-\frac{1}{n},n}(\partial B,\rn)$ be continuous. Then there is a continuous mapping 
	$g:\overline{B(0,1)}\to\rn$ so that $g\in W^{1,n}\cap C^1_{\operatorname{loc}}(B(0,1),\rn)$, $g=f$ on $\partial B(0,1)$ and 
	$$
	\|Dg\|_{L^n(B(0,1))}\leq C [f]_{W^{1-\frac{1}{n},n}(\partial B(0,1),\rn)}. 
	$$
	
	Moreover, there is a continuous extension operator, i.e. if $f_k\to f$ in $W^{1-\frac{1}{n},n}(\partial B)$ and uniformly, then the extensions satisfy
	$$
	g_k\to g\text{ in }W^{1,n}(B)\text{ and }g_k\to g\text{ uniformly on }\overline{B}. 
	$$
\end{proclaim}
\begin{proof}[Sketch of proof]
	Let $B=B(0,1)\subset\mathbb{R}^n$, $n\geq 2$, and choose
	$g=Ef$, where $E$ is the componentwise Poisson extension:
	$$
	Ef(x)=\frac{1-|x|^2}{|\mathbb{S}^{n-1}|}
	\int_{\mathbb{S}^{n-1}}
	\frac{f(\xi)}{|x-\xi|^n}\,d\sigma(\xi),
	\qquad x\in B.
	$$
	For continuous boundary data,
	$Ef\in C(\overline{B};\rn)
	\cap C^\infty(B;\rn)$
	and $Ef=f$ on $\partial B$.
	The harmonic extension estimate and linearity give
	$$
	\|Ef_k-Ef\|_{W^{1,n}(B)}
	\leq C\|f_k-f\|_{W^{1-1/n,n}(\partial B)}
	\to 0.
	$$
	Moreover, positivity and normalization of the Poisson kernel give
	$$
	\|Ef_k-Ef\|_{C(\overline{B})}
	\leq \|f_k-f\|_{C(\partial B)}
	\to 0.
	$$
\end{proof}

We know that for $sp>n$ the space $W^{s,p}$ is embedded into $C^{0,s-\frac{n}{p}}$ {locally}, more precisely for every cube $Q(c,R)\subset \Omega$ we have (see e.g. \cite[(2.1)]{HMM})
\eqn{emb}
$$
\sup_{x,y\in Q(c,R)} \frac{|f(x)-f(y)|}{|x-y|^{s-\frac{n}{p}}}\leq C \Bigl(\int_{Q(c,R)}\int_{Q(c,R)}\frac{|f(x)-f(y)|^p}{|x-y|^{n+sp}}\; dx\; dy\Bigr)^{\frac{1}{p}}.
$$

The following result is taken from \cite[Lemma A.2]{LS}. 
\prt{Lemma}
\begin{proclaim}\label{lm-2}
	Let $\Omega\subset \rn$ be a bounded domain with smooth boundary, $s\in (0,1)$, $p>1$, and $f\in W^{s,p}(\Omega)$. 
	Let $x_0\in\Omega$ and {$B(x_0,R)\subset\Omega$.} Then there is a representative of $f$ such that 
	$f\in W^{s,p}(\partial B(x_0,r))$ for a.e. $r\in (0,R)$ and we have an estimate 
	$$
	\int_0^{R} [f]_{W^{s,p}(\partial B(x_0,r))}^p dr
	\leq C(n,p, s) [f]_{W^{s,p}(B(x_0,R))}^p.
	$$
\end{proclaim}

To define the $(INV)$ condition for our mapping $f\in W^{s,p}(\Omega,\rn)$ we need to pick the precise representative of $f$ (here $\lim$ is applied in each coordinate) 
\eqn{precise}
$$
f^*(x)=\begin{cases}\lim_{r\to 0+}\frac{1}{|B(x,r)|}\int_{B(x,r)}f & x\text{ is a Lebesgue point of }f\\
0 & x\text{ is not a Lebesgue point of }f\end{cases}
$$
and let us recall that $f^*$ is Borel measurable. 
It is known (see e.g. \cite[Proposition 2.2]{SS}) that up to a set of dimension {at most} $n-sp$ we know that 
\eqn{qqq}
$$
\lim_{r\to 0+}\oint_{B(x,r)}|f(z)-f^*(x)|\; dz=0 
$$
and that $f^*$ is continuous when restricted to a.e. hyperplane parallel  to coordinate axes (see e.g. analogy of Lemma \ref{lm-2} for hyperplanes and embedding into H\"older space on this $(n-1)$-dimensional space). Since $sp>n-1$ we especially get that $\mathcal{H}^1$ measure of the critical set is zero so 
\eqref{qqq} holds for every point of the hyperplane for a.e. hyperplane parallel to coordinate axes. 

\subsection{$(INV)$ condition}

Let $Q\subset\rn$ be a cuboid (or a ball).
Suppose that $f\colon \partial Q \to \mathbb{R}^n$ is continuous,
following \cite{MS} we define a {\it topological image} of $Q$ as
$$
\im_T (f,Q):=\bigl\{y\in \rn\setminus f(\partial Q):\ \deg(f,Q,y)\neq 0\bigr\}.
$$
Here $\deg(f,Q,y)$ denotes $\deg(\tilde{f},Q,y)$, where $\tilde{f}$ is any continuous extension of $f|_{\partial Q}$ (recall that degree depends only on boundary values). 
Denote
$$
E(f,Q):=\im_T (f,Q)\cup f(\partial Q).
$$

From here on, we use the precise representative of $f$ given by \eqref{precise}. 
From the previous subsection, we know that $f$ is continuous on a.e. hyperplane parallel to coordinate axes (more precisely on the intersection of hyperplane and $\Omega$), that it belongs to $W^{s,p}_{\operatorname{loc}}$ there and that we have \eqref{qqq} for all points in those hyperplanes. 
We call these hyperplanes good and a cuboid $Q\subset\Omega$ is called good if each of all its sides lie in a good hyperplane.

\begin{definition}
	Let $f\in W^{s,p}(\Omega,\mathbb{R}^n)$ with $sp>n-1$. We say that $f$ satisfies $(INV)$ if for almost every good cuboid $Q\subset\subset \Omega$ we have 
	\begin{enumerate}
		\item its restriction to $\partial Q$ is in $W^{s,p}(\partial Q, \rn)$;
		\item $f(x)\in \im_T (f,Q)\cup f(\partial Q)$ for a.e.\ $x\in \overline{Q}$;
		\item $f(x)\notin \im_T (f,Q)$ for a.e.\ $x\in\Omega\setminus Q$.
	\end{enumerate}
	Here, ``for almost every good cuboid'' is understood in the following
	sense: there exist sets $Z_i=Z_i(f)\subset\mathbb{R}$,
	$i=1,\ldots,n$, with $\mathcal{L}^1(Z_i)=0$, containing the
	exceptional parameters of the hyperplanes which are not good, such
	that conditions (1)--(3) hold for every cuboid
	\[
	Q=\prod_{i=1}^n(a_i,b_i)\subset\subset\Omega,
	\qquad a_i<b_i,\qquad a_i,b_i\notin Z_i
	\quad\text{for every }i.
	\]
	The sets $Z_i$ are fixed for the mapping $f$ and do not depend on $Q$.
	In the definition of $(INV_D)$ below, after possibly enlarging these
	null sets, the additional degree condition is likewise required for
	every cuboid in this family.
\end{definition}

\begin{definition}
	Let $f\in W^{s,p}(\Omega,\mathbb{R}^n)$ with $sp>n-1$. We say that $f$ satisfies $(INV_D)$ if it satisfies $(INV)$ and moreover $\deg(f,Q,y)=1$ for every $y\in \im_T(f,Q)$ (and 
	$\deg(f,Q,y)=0$ for every $y\notin \im_T(f,Q)\cup f(\partial Q)$).   
\end{definition}

We call a good shape a union of finitely many good cuboids $S=\bigcup_{i=1}^k Q_i$. We define its topological image as $\im_T(f,S)=\bigl\{y\in \rn\setminus f(\partial S):\ \deg(f,S,y)\neq 0\bigr\}$.  

\prt{Lemma}

\subsection{Lusin $(N)$ condition up to a null set}

\begin{lemma}\label{Nset}
	Let $f:\Omega\to\rn$ be a measurable mapping which is 1-1 a.e. Then there is a null set $N\subset \Omega$ such that $f|_{\Omega\setminus N}$ satisfies the Lusin $(N)$ condition, i.e. for every $A\subset \Omega\setminus N$ with $|A|=0$ we have $|f(A)|=0$.
	
	The same conclusion holds under the assumption that $f$ is measurable and 1-1 a.e. in the target, i.e. there is {a null} set $E\subset\rn$ so that for every $y\in \rn\setminus E$ there is at most one $x\in\Omega$ with $f(x)=y$.  
\end{lemma}
\begin{proof}
	Let us first assume that $f$ is 1-1 a.e. 
	Denote by $N_1$ the null set so that $f|_{\Omega\setminus N_1}$ is 1-1 and so that 
	$f|_{\Omega\setminus N_1}$ is Borel measurable. Define a Borel measure on $\Omega\setminus N_1$ by 
	$$
	\mu(A)=|f(A)|\text{ for Borel sets }A\subset \Omega\setminus N_1. 
	$$
	The additivity of this set function is clear and it is well-defined as images of Borel sets by Borel measurable 1-1 map are Borel by Lusin-Souslin theorem (see e.g \cite[Corollary 15.2.]{Ke}).
	
	By Radon-Nikodym theorem, we can decompose $\mu$ into absolutely continuous with density $\theta$ and singular part
	$$
	\mu=\mu_a+\mu_s
	$$  
	and we know that there is a null set $N_2$ so that 
	$$
	\text{ for }N:=N_1\cup N_2\text{ we have }\mu_s(\Omega\setminus N)=0. 
	$$
	We claim that $f$ satisfies the Lusin $(N)$ condition on $\Omega\setminus N$. Let $A\subset \Omega\setminus N$ satisfy $|A|=0$, then
	$$
	|f(A)|=\mu(A)=\mu_a(A)+\mu_s(A)=\int_A \theta+0=0.
	$$
	
	Now let us assume that $f$ is 1-1 a.e. in the target and let $E$ be the set of potential noninjectivity there. Let us denote 
	$$
	\Omega_0:=\Omega\cap f^{-1}(\rn\setminus E). 
	$$
	Then $f|_{\Omega_0}$ is 1-1 a.e. and by the first part of the proof we know that there is a set $N$ so that $f:\Omega_0\to\rn$ satisfies the Lusin $(N)$ condition on $\Omega_0\setminus N$. 
	We claim that $f:\Omega\to\rn$ also satisfies the Lusin $(N)$ condition {on $\Omega\setminus N$}. Assume that $A\subset \Omega\setminus N$ satisfies $|A|=0$, then
	$$
	\begin{aligned}
		f(A)&=f(A\cap \Omega_0)\cup f(A\cap (\Omega\setminus\Omega_0))\\
		&=f(A\cap \Omega_0)\cup f(A\cap (f^{-1}(E)))\subset f(A\cap \Omega_0)\cup E. \\
	\end{aligned}
	$$  
	Now $E$ is null set and so is $f(A\cap \Omega_0)$ as $f$ satisfies $(N)$ on $\Omega_0\setminus N$ and thus $|f(A)|=0$ and our conclusion follows. 
\end{proof}

\section{Stability of the $(INV)$ conditions and injectivity a.e.}

\subsection{Stability of the $(INV)$ {and $(INV_D)$ conditions}}

The following statement was shown in \cite[proof of Lemma 3.1]{HMM}. 

\begin{lemma}\label{le:}
Let $\Omega\subset \rn$ be a bounded domain and let $\tilde{\Omega}\subset\subset\Omega$. 
Assume that $\{f_j\}$ converges to $f$ weakly in $W^{s, p}(\Omega, \mathbb R^n)$ for some $0<s<1$ and $1<p<\infty$. For $i\in\{1,\hdots,n\}$ and $t\in\er$ denote $H_t:=\tilde{\Omega}\cap \{x_i=t\}$. 
There exists a null subset $N_i\subset\mathbb R$ such that for every $t\in \er\setminus N_i$, there exists a subsequence $\{f_j\}$ (for simplicity still denoted as {$\{f_j\}$}) such that 
\begin{equation}\label{eq:weakcon}
f_j\rightharpoonup f\ \ {\rm in}\ \ W^{s, p}(H_t, \mathbb R^n).
\end{equation}
Furthermore, if $sp>n-1$, then 
\begin{equation}\label{eq:unifromcon}
f_j\rightarrow f\ \ {\rm uniformly\ on}\ H_t.
\end{equation}
\end{lemma}

\begin{lemma}\label{le:stability} 
Let $\Omega\subset \rn$ be a bounded domain, $s\in(0, 1)$ and $sp>n-1$. Suppose $\{f_j\}\subset W^{s, p}(\Omega,\mathbb R^n)$ and weakly converges to $f$ in $W^{s, p}(\Omega, \mathbb R^n)$. If $f_j$ satisfies the condition ($INV$) for every $j$, then $f$ also satisfies the condition ($INV$). Moreover, if $f_j$ satisfies the condition ($INV_D$) for every $j$, then $f$ also satisfies the condition ($INV_D$).
\end{lemma}
\begin{proof}
From the previous lemma, we know that for a.e. hyperplane parallel to coordinate axis we know that (up to a subsequence) $f_j\to f$ uniformly on this hyperplane. 
It follows that for a.e. cuboid $Q\subset\subset\Omega$ we can assume that all $f_j$ and $f$ are continuous on $\partial Q$ and that (up to a subsequence) $f_j\to f$ uniformly on $\partial Q$.
Since $f_j\to f$ in $L^p$ we can assume (up to a subsequence) that $f_j\to f$ pointwise a.e. 
For $x\in \Omega$ with $y=f(x)\notin f(\partial Q)$ {and $f_j(x)\to f(x)$,} we choose $\eta>0$ so that $B(y,2\eta)\subset\rn\setminus f(\partial Q)$ (thus $\deg(f,Q,\cdot)$ is constant on $B(y,\eta)$).  {There exists a sufficiently large $j_0\in\mathbb N$ such that for every $j>j_0$, we have} 
$\|f-f_j\|_{L^{\infty}(\partial Q)}<\eta$ and $|f_j(x)-f(x)|<\eta$ which imply that 
$$
\deg(f_j,Q,f_j(x))=\deg(f,Q,f_j(x))=\deg(f,Q,f(x)).
$$ 

By the $(INV)$ condition for $f_j$, for almost every $x\in Q$ with $f(x)\notin f(\partial Q)$ {and $f_j(x)\to f(x)$,} we have $\deg(f_j,Q,f_j(x))\neq 0$ for {sufficiently large $j\in\mathbb N$} and thus $\deg(f,Q,f(x))\neq 0$. Similar reasoning shows 
that $\deg(f,Q,f(x))=0$ for a.e. $x\in \Omega\setminus (Q\cup E_{\delta})$ and the $(INV)$ condition for $f$ follows. 

If all $f_j$ satisfy $(INV_D)$ then moreover for every fixed \(y\notin f(\partial Q)\), uniform boundary convergence gives
\[
\deg(f,Q,y)=\deg(f_j,Q,y)\in\{0,1\}
\]
for all sufficiently large \(j\) which gives us $(INV_D)$ for $f$.
 \end{proof}

\subsection{Injectivity a.e. in the target}




In the Sobolev $W^{1,p}$ setting {with} $p>n-1$, we know that image of a.e. hyperplane is $(n-1)$-dimensional. 
This is not true in our situation but at least the image of a.e. hyperplane cannot have positive measure.  

\begin{lemma}\label{n-1} Let $\Omega\subset \rn$ be a bounded domain, $f\in W^{s,p}(\Omega,\rn)$, $s\in(\frac{n-1}{n},1)$, $p\in(1,\infty)$ and $sp>n-1$. Then $|f(\partial Q)|=0$ for a.e. cuboids $Q\subset\subset\Omega$.
\end{lemma}

\begin{proof}
    Without loss of generality we assume that $f\in W^{s,p}(\partial Q,\rn)$ and that 
		$Q=Q(0,1)$. Let us denote $H$ one face of $Q$. It is enough to show that $|f(H)|=0$.

    We divide $H$ into $N^{n-1}$ squares of sidelength $2/N$. We denote the collection of these squares {by} $\Q$. Then we have
\[
0<\bigl|f\bigl(H\bigr)\bigr|\leq \Bigl|\bigcup_{Q\in\Q}f(Q)\Bigr|\leq\sum_{Q\in\Q}|f(Q)|\leq \sum_{Q\in\Q}(\mathrm{osc}_Qf)^n.
\]
For each such a $(n-1)$-dimensional square $Q\in\Q$ we pick points $x_Q,y_Q\in Q$ where the oscillation of $f$ is  almost attained and we have the following  {estimate}
\begin{equation}\label{eee}
    0<\frac{\bigl|f\bigl(H\bigr)\bigr|}{2}\leq  \sum_{Q\in\Q}|f(x_Q)-f(y_Q)|^n.
\end{equation}

Since $sp>n-1$ we get embedding into H\"older spaces on this $(n-1)$-dimensional square $Q$ with a constant $C$ independent of the size of the cube $Q$ (see (\ref{emb}))
$$
|f(x_Q)-f(y_Q)|\leq C |x_Q-y_Q|^{s-\frac{n-1}{p}}\Bigl(\int_{Q}\int_Q\frac{|f(x)-f(y)|^p}{|x-y|^{n-1+sp}}\; dx\; dy\Bigr)^{\frac{1}{p}}.
$$
For $p\geq n$ we raise this estimate to $n$, use $|x_Q-y_Q|\leq C/N$, apply H\"older's inequality and sum over $Q$ to get
$$
\begin{aligned}
\sum_{Q\in\Q} |f(x_Q)-f(y_Q)|^n &\leq \frac{C}{N^{(s-\frac{n-1}{p})n}} \sum_{Q\in\Q} \Bigl(\int_{Q}\int_Q\frac{|f(x)-f(y)|^p}{|x-y|^{n-1+sp}}\; dx\; dy\Bigr)^{\frac{n}{p}}\\
&\leq \frac{C}{N^{(s-\frac{n-1}{p})n}} \Bigl(\sum_{Q\in\Q} \int_{Q}\int_Q\frac{|f(x)-f(y)|^p}{|x-y|^{n-1+sp}}\; dx\; dy\Bigr)^{\frac{n}{p}}\Bigl(\sum_{Q\in\Q} 1\Bigr)^{1-\frac{n}{p}}\\
&\leq C \Bigl(\int_{H}\int_{H}\frac{|f(x)-f(y)|^p}{|x-y|^{n-1+sp}}\; dx\; dy\Bigr)^{\frac{n}{p}}\frac{N^{(n-1)(1-\frac{n}{p})}}{N^{(s-\frac{n-1}{p})n}}.\\
\end{aligned}
$$  
Since $(n-1)(1-\frac{n}{p})<(s-\frac{n-1}{p})n$ (by our assumption $s>\frac{n-1}{n}$) we have that the right hand side tends to zero as $N\to \infty$. In the case $p<n$ the estimate is even simpler
$$
\begin{aligned}
	\sum_{Q\in\Q} |f(x_Q)-f(y_Q)|^n &\leq \frac{C}{N^{(s-\frac{n-1}{p})n}} \sum_{Q\in\Q} \Bigl(\int_{Q}\int_Q\frac{|f(x)-f(y)|^p}{|x-y|^{n-1+sp}}\; dx\; dy\Bigr)^{\frac{n}{p}}\\
	&\leq \frac{C}{N^{(s-\frac{n-1}{p})n}} \Bigl(\sum_{Q\in\Q} \int_{Q}\int_Q\frac{|f(x)-f(y)|^p}{|x-y|^{n-1+sp}}\; dx\; dy\Bigr)^{\frac{n}{p}}\\
\end{aligned}
$$
which again tends to zero as $N\to\infty$. 
\end{proof}

In the Sobolev $W^{1,p}$ setting {with $p>n-1$}, it is true that $f$ is injective a.e. in the domain, i.e. up to a null set {$N\subset\Omega$,} $f|_{\Omega\setminus N}$ is injective. Here we can show that $f$ is injective a.e. in the target. Let us note that injectivity a.e. in the target and injectivity a.e. in the domain are not the same (see \cite{BHM}).  

\begin{thm}\label{injective} Let $\Omega\subset \rn$ be a bounded domain, $s\in(\frac{n-1}{n},1)$, $\in(1,\infty)$, $sp>n-1$ and let $f\in W^{s,p}(\Omega,\rn)$ satisfy the (INV) condition. Then for almost every $y\in f(\Omega)$ there is only one $x\in\Omega$ such that $f(x)=y$.
\end{thm}

\begin{proof} 
For $a,b\in\rn$, $a_i<b_i$ we denote a good cuboid $Q(a,b)=\prod_{i=1}^n(a_i,b_i)$. Consider a parameter space
\[
P=\{(a,b)\in\mathbb{R}^{2n}:a_i<b_i, i=1,...,n, Q(a,b)\subset\subset\Omega\}.
\]
Note that $P$ is nonempty and open. We know from the definition of (INV) condition and Lemma \ref{n-1} that for almost every $(a,b)\in P$ the good cuboid $Q(a,b)$ satisfies the (INV) condition and $|f(\partial Q(a,b))|=0$. Hence we can choose a countable dense subset of $P$ such that $Q_i=Q(a_i,b_i)$ satisfies the two conditions above. Define a set
$$
Y=\{0\}\cup\bigcup_{i=1}^\infty f(\partial Q_i), 
$$
it is clear that $|Y|=0$. Now every $y\in\rn\setminus Y$ has at most one preimage. Suppose, to the contrary, that there exist $v\neq w$ such that $f(v)=f(w)=y\notin Y$. Since $y\neq 0$, and we work with a precise representative defined by (\ref{precise}), both $v$ and $w$ are Lebesgue points of $f$. Consider a set
$$
\{(a,b)\in P: v\in Q(a,b), w\notin Q(a,b)\},
$$
this set is nonempty and open. We can therefore find $j$ such that $v\in Q_j$ and $w\notin Q_j$. Then
$$
y=f(v)\in\im_T(f,Q_j)\cup f(\partial Q_j)
$$
and
$$y=f(w)\notin \im_T(f,Q_j).
$$
This gives us $y\in f(\partial Q_j)\subset Y$, which is a contradiction.

\end{proof}

\section{Estimates of the degree and change of variables formula}

\begin{thm}\label{estdegree}
Let $B(r)\subset \rn$ be a ball, $s>1-\frac{1}{n}$ and $sp>n-1$. Assume that $f\in W^{s,p}(\partial B(r),\rn)$ is continuous. Then
$$
\int_{\rn}|\deg(f,B(r),y)|\; dy\leq C r^{n(s-\frac{n-1}{p})}[f]^n_{W^{s,p}(\partial B(r),\rn)}.
$$
\end{thm}
\begin{proof}
By embedding theorem we know that $f\in W^{1-\frac{1}{n},n}$ (see e.g. \cite[page 196]{Tr}),  so we can use Theorem \ref{trace} to extend $f$ to $g:\overline{B(0,1)}\to\rn$ {with $g\in W^{1, n}(B(r), \mathbb R^n)\cap C^1_{\rm loc}(B(r), \mathbb R^n)$}. As $g=f$ on $\partial B(0,1)$ we obtain that $\deg(f,B,y)=\deg(g,B,y)$ and since $g\in C^1_{\operatorname{loc}}$ we can use change of variables and Theorem \ref{trace} to get
$$
\begin{aligned}
\int_{\rn}|\deg(f,B,y)|\; dy&=\int_{\rn}|\deg(g,B,y)|\; dy\leq \int_{B}|J_g|\\
&\leq \int_{B}|Dg|^n\leq  C(r)[f]^n_{W^{s,p}(\partial B,\rn)}\\
\end{aligned}
$$  
and the exact form of the constant $C(r)$ can be found by the scaling argument. 
\end{proof}

\begin{lemma}\label{spheres}
	Let $n\geq 2$, $0<s<1$, $1<p<\infty$, and
	$B=B(a,R)\subset\mathbb{R}^n$. Suppose that
	$f_k,f\in W^{s,p}(B,\rn)$ and
	\[
	f_k\to f
	\qquad\text{strongly in }W^{s,p}(B,\rn).
	\]
	Then there exist a subsequence $f_{k_j}$ and a measurable set
	$N\subset(0,R)$ with $\mathcal{L}^1(N)=0$ such that, for every
	$r\in(0,R)\setminus N$, the restrictions of $f$ and all $f_{k_j}$
	belong to $W^{s,p}(\partial B(a,r),\rn)$ and
	\begin{equation}\label{eq:spherical-strong-convergence}
		f_{k_j}|_{\partial B(a,r)}\to
		f|_{\partial B(a,r)}
		\qquad\text{strongly in }
		W^{s,p}(\partial B(a,r);\mathbb{R}^n).
	\end{equation}
	The subsequence is independent of the radius $r$.
	
	If, in addition, $sp>n-1$, then, after taking the continuous
	representatives of these restrictions,
	\begin{equation}\label{eq:spherical-uniform-convergence}
		\|f_{k_j}-f\|_{C(\partial B(a,r))}\to 0
		\qquad\text{for every }r\in(0,R)\setminus N.
	\end{equation}
\end{lemma}

\begin{proof}
By Lemma \ref{lm-2}
	\begin{equation}\label{eq:spherical-seminorm-estimate}
		\int_0^R
		[u]_{W^{s,p}(\partial B(a,r))}^{p}\,dr
		\leq C[u]_{W^{s,p}(B)}^{p},
		\qquad u\in W^{s,p}(B;\mathbb{R}^n).
	\end{equation}
	Polar coordinates also give
	\[
	\int_0^R\|u\|_{L^p(\partial B(a,r))}^{p}\,dr
	=\|u\|_{L^p(B)}^{p}.
	\]
	Consequently, with the convention
	$\|u\|_{W^{s,p}}^p=\|u\|_{L^p}^p+[u]_{W^{s,p}}^p$,
	\begin{equation}\label{eq:spherical-full-norm-estimate}
		\int_0^R\|u\|_{W^{s,p}(\partial B(a,r))}^{p}\,dr
		\leq C\|u\|_{W^{s,p}(B)}^{p}.
	\end{equation}

After discarding a null set of radii we may assume that $f_k,f\in W^{s,p}(\partial B(a,r),\rn)$. 
		By strong convergence, we can choose strictly increasing indices
	$k_j$ such that
	\begin{equation}\label{eq:summable-ambient-errors}
		\|f_{k_j}-f\|_{W^{s,p}(B)}^{p}\leq 2^{-j}
		\qquad\text{for every }j\geq 1.
	\end{equation}
	Applying \eqref{eq:spherical-full-norm-estimate} to $f_{k_j}-f$ we obtain
	\begin{align*}
		\int_0^R\sum_{j=1}^{\infty}
		\|f_{k_j}-f\|_{W^{s,p}(\partial B(a,r))}^{p}\,dr
		&=\sum_{j=1}^{\infty}\int_0^R
		\|f_{k_j}-f\|_{W^{s,p}(\partial B(a,r))}^{p}\,dr\\
		&\leq C\sum_{j=1}^{\infty}
		\|f_{k_j}-f\|_{W^{s,p}(B)}^{p}\\
		&\leq C\sum_{j=1}^{\infty}2^{-j}<\infty.
	\end{align*}
	Thus, after enlarging the discarded null set to a null set $N$,
	\[
	\sum_{j=1}^{\infty}
	\|f_{k_j}-f\|_{W^{s,p}(\partial B(a,r))}^{p}<\infty
	\qquad\text{for every }r\in(0,R)\setminus N.
	\]
	The terms of this series tend to zero, proving
	\eqref{eq:spherical-strong-convergence} along the same subsequence
	for every such radius.
	
	Finally, if $sp>n-1$, the fractional Sobolev--Morrey embedding
	on each fixed sphere gives
	\[
	\|v\|_{C(\partial B(a,r))}
	\leq C_r\|v\|_{W^{s,p}(\partial B(a,r))}.
	\]
	Applying this to the continuous representative of $f_{k_j}-f$
	proves \eqref{eq:spherical-uniform-convergence}.
\end{proof}

\begin{proof}[Proof of Theorem \ref{changevar}]
	
We fix a ball $B\subset\subset\Omega$ such that $f\in W^{s,p}(\partial B,\rn)$,  $|f(\partial B)|=0$  and so that the convolution approximation $f_k$ of $f$ satisfy (up to a subsequence that we denote the same) $f_k\to f$ in $W^{s,p}(\partial B,\rn)$ and uniformly. All these properties hold for a.e. ball by Lemma \ref{lm-2}, Lemma \ref{n-1} and Lemma \ref{spheres}. 
	
Let us consider extension of $f_k$ to $g_k\in W^{1,n}(B)$ given by Theorem \ref{trace}.
Since $sp>n-1$, $W^{s, p}(\partial B, \rn)$ is continuously embedded into $W^{1-\frac{1}{n}, n}(\partial B, \rn)$ (see e.g. \cite[page 196]{Tr}) and we obtain that 
$f_k\to f$ in $W^{1-\frac{1}{n},n}(\partial B,\rn)$. Now Theorem \ref{trace} gives us 
$$
g_k\to g\text{ in }W^{1,n}(B)\text{ and }g_k\to g\text{ uniformly on }\overline{B}. 
$$
 


Let us fix $\epsilon>0$. By the absolute continuity of the integral we can find {$\delta>0$} small enough such that for every {measurable} set $E$ with  
$$
|E|<\delta\Rightarrow\int_{E}|J_g(x)|\; dx<\epsilon. 
$$
Let us denote 
{$$
\mathcal N_\eta:=\bigl\{y\in \rn: \dist(y,f(\partial B))< \eta\bigr\}.
$$}
Since $f_k$ converges to $f$ uniformly on $\partial B$, for arbitrary small $\eta>0$, there exists $k_0\in\mathbb N$ such that 
\eqn{aaa}
$$
\deg(f_k, B, y)=\deg(f, B, y)\text{ for every }y\in\rn\setminus \mathcal {N_\eta}\text{ and every }k\geq k_0.
$$
Since 
{
$$\bigcap_{\eta>0} g^{-1}(\mathcal N_{2\eta})=g^{-1}(g(\partial B)),$$
we can fix $\eta>0$ small enough so that 
$$|g^{-1}(\mathcal N_{2\eta})\setminus g^{-1}(g(\partial B))|<\delta. 
$$}
By combining inequalities above, we obtain
$$
\int_{g^{-1}(\mathcal N_{2\eta})\setminus g^{-1}(g(\partial B))}|J_g(x)|\; dx<\epsilon. 
$$
{Since $g$ is smooth outside of $\partial B$, $|\partial B|=0$ and $|f(\partial B)|=0$ (see Lemma \ref{n-1}), the change of variables formula gives that}
$$
\int_{g^{-1}(g(\partial B))}|J_g(x)|\; dx=\int_{g^{-1}(g(\partial B))\setminus \partial B}|J_g(x)|\; dx\leq 
\int_{g(\partial B)}N(g,y)\; dy=0
$$
{where
$$N(g,y):=\#\{x\in\Omega: g(x)=y\}$$
is the cardinality of the preimage of $y$.
Hence 
$$
\int_{g^{-1}(\mathcal N_{2\eta})}|J_g(x)|\; dx<\epsilon. 
$$}
We can assume that {there exists a sufficiently large $k_1\in\mathbb N$ such that} for $k\geq k_1$ we have $\|g-g_k\|_{\infty}<\eta$ and hence {for every $x\in g_k^{-1}(\mathcal N_{\eta})$, we have 
$$|g(x)-g_k(x)|<\eta$$\text{ and thus }$$g(x)\in 
\mathcal N_{\eta}+B(0,\eta)=\mathcal N_{2\eta}\Rightarrow x\in g^{-1}(\mathcal N_{2\eta}). 
$$
}Since $J_{g_k}$ converge to $J_g$ in $L^1$ we obtain {that there exists a sufficiently large $k_2\in\mathbb N$ such that} for $k\geq k_2${
\begin{eqnarray}\label{acc}
\int_{g_k^{-1}(\mathcal N_{\eta})}|J_{g_k}(x)|\; dx&\leq& \int_{g^{-1}(\mathcal N_{2\eta})}|J_{g_k}(x)|\; dx\\
&\leq& \int_{g^{-1}(\mathcal N_{2\eta})}|J_{g}(x)|\; dx+\int_{\Omega}|J_g-J_{g_k}|<2\epsilon.\nonumber
\end{eqnarray}}

For every $k\in\mathbb N$, for every {$y\in\mathcal N_\eta$}, one has
\[|\deg(f_k, B, y)|=|\deg(g_k, B, y)|\leq N(g_k, B, y).\]
Since $g_k$ is smooth for every $k$, the area formula gives us
$$
\int_{\mathcal N_\eta}|\deg(f_k, B, y)|dy\leq \int_{\mathcal N_\eta}N(g_k, B, y)dy=\int_{g_k^{-1}(\mathcal N_\eta)}|J_{g_k}(x)|dx<2\epsilon
$$
and similarly we can estimate $\int_{\mathcal N_\eta}|\deg(f, B, y)|dy$. 
Hence using \eqref{aaa} we have for $k\geq \max\{k_0,k_1,k_2\}$ 
\begin{eqnarray}
\int_{\rn}\left|\deg(f_k, B, y)-\deg(f, B, y)\right|dy\leq \int_{\mathcal N_\eta}\left(|\deg(f_k, B, y)|+|\deg(f, B, y)|\right)dy\leq 4\epsilon.\nonumber
\end{eqnarray}
It implies 
\eqn{limdeg}
$$
\lim_{k\to \infty}\int_{\rn}\deg(f_k, B, y)\; dy=\int_{\rn}\deg(f, B, y)\; dy.
$$

For a given ball $B(x_0,R)\subset\subset \Omega$ we denote $B_r:=B(x_0,r)$ {for $0<r<R$} and for radii as in \eqref{limdeg} we set
$$
  F_k(r):=\int_{\rn}\deg(f_k,B_r,y)\dd y,
  \qquad
  F(r):=\int_{\rn}\deg(f,B_r,y)\dd y.
$$
The functions $F_k$ are clearly measurable and by \eqref{limdeg} $F$ is measurable as well. 
After passing to a subsequence, still denoted by $f_k$, we can arrange as in the proof of Lemma \ref{spheres} that 
\eqn{eq:summable-errors}
$$
 \sum_{k=1}^{\infty}\int_0^R
 [f_k-f]_{W^{s,p}(\partial B_r)}^p\; dr 
 \leq C \sum_{k=1}^{\infty}\|f_k-f\|_{W^{s,p}(B_R)}^p<\infty.
$$
It follows from \eqref{eq:summable-errors} and $[f]_{W^{s,p}(\partial B_r)}^p\in L^1(0,R)$ that
$$
  h(r):=\sup_{k\geq1}[f_k]_{W^{s,p}(\partial B_r)}^p
  \quad\text{belongs to }L^1(0,R).
$$
Denoting $\beta:=n(s-\frac{n-1}{p})>0$ we obtain from Theorem \ref{estdegree} that
$$
  |F_k(r)|\leq C R^{\beta}h(r)^{n/p}=:G(r)
  \qquad\text{for almost every }r\in(0,R).
$$
Since $p\geq n$ it is easy to find out that the majorant $G$ is integrable using $h\in L^1$ and H\"older's inequality. 
Thus \eqref{limdeg} and dominated convergence imply
\begin{equation}\label{eq:L1-radial-convergence}
  F_k\longrightarrow F\quad\text{in }L^1(0,R),
  \qquad F\in L^1(0,R).
\end{equation}

Let $\eta\in C^\infty([0,\infty))$ be constant near $0$ and vanish
on a neighborhood of $[R,\infty)$. Then
\[
  \varphi(x):=\eta(|x-x_0|)\in C_c^\infty(B_R),
  \qquad
  \eta(t)=-\int_t^R\eta'(r)\dd r.
\]
Fubini's theorem and Change of variables via degree Theorem 2.1 therefore give
\eqn{eq:radial-smooth}
$$
\begin{aligned}
  \J_{f_k}(\varphi)
  &=\int_{B_R}\eta(|x-x_0|)\det Df_k(x)\dd x\notag\\
  &=-\int_0^R\eta'(r)
      \left(\int_{B_r}\det Df_k(x)\dd x\right)\dd r\notag=-\int_0^R\eta'(r)F_k(r)\dd r.\\
\end{aligned}
$$
{Under our assumptions $W^{s,p}\hookrightarrow W^{1-1/n,n}$,  we have $\J_{f_k}(\varphi)\to \J_{f}(\varphi)$. Using
\eqref{eq:L1-radial-convergence}, one can obtain}
\begin{equation}\label{eq:radial-limit}
   \J_{f}(\varphi)
  =-\int_0^R\eta'(r)F(r)\dd r.
\end{equation}

Choose $r_0\in(0,R)$ which is both a good radius for \eqref{limdeg} and 
a Lebesgue point of $F$. We pick a sequence of radial functions $\phi_k\nearrow \chi_{B_{r_0}}$ so that 
$$
\chi_{B_{r_0-\frac{1}{k}}}
\leq \phi_k\leq \chi_{B_{r_0}}\text{ and }|\nabla \phi_k|\leq Ck,\text{ i.e. }\operatorname{supp}(\eta'_k)\subset\bigl[r_0-\frac{1}{k},r_0\bigr]\text{ and }|\eta'_k|\leq Ck.
$$
{Then we have}
$$
\J_{f}(B_{r_0})= \lim_{k\to\infty}\J_{f}(\varphi_k)
=\lim_{k\to\infty} -\int_0^R\eta_k'(r)F(r)\dd r
$$ 
{Using the fact that $r_0$ is a Lebesgue point of $F$, one can obtain }
$$
\begin{aligned}
\Bigl|-\int_0^R\eta_k'(r)F(r)\dd r-F(r_0)\Bigr|&= 
\Bigl|-\int_0^R\eta_k'(r)(F(r)-F(r_0))\dd r\Bigr|\\
&\leq Ck\int_{r_0-\frac{1}{k}}^{r_0}|F(r)-F(r_0)| \dd r\overset{k\to\infty}{\to} 0. \\
\end{aligned}
$$
{Combining two equations above, we can obtain the desired result.}
\end{proof}





\section{Lusin $(N^{-1})$ condition and finer change of variables for $(INV_D)$}


\begin{remark}\label{ninverse}
In the Sobolev $W^{1,p}$ setting, we know that the condition $J_f>0$ a.e. implies the validity of the Lusin $(N^{-1})$ condition, i.e. that for every set $N\subset \rn$ with $|N|=0$ we have $|f^{-1}(N)|=0$. However, the condition $\mathcal{J}_f>0$ does not guarantee that. Indeed, the inverse mapping of standard Ponomarev's example (see e.g. \cite[Theorem 4.15]{HK}) satisfies $\mathcal{J}_f>0$ but the Lusin $(N^{-1})$ condition fails - the reason is that the set $f^{-1}(N)$ is of positive measure but totally disconnected so $\operatorname{supp}(\varphi)$ intersects some part outside of $f^{-1}(N)$ so $\mathcal{J}_f(\varphi)>0$ for every nontrivial $\varphi\geq 0$.  
 \end{remark} 

{In our situation we can at least show that the Lusin $(N^{-1})$ holds if we moreover assume that 
$(\mathcal{J}_f)_a>0$. }

\begin{lemma}\label{vitali}
Let $\Omega\subset \rn$ be a bounded domain, $1-\frac{1}{n}<s<1$, $p\in[n,\infty)$ and $sp>n-1$. Let $f\in W^{s,p}(\Omega,\rn)$ satisfy $\mathcal{J}_f\geq 0$ and the $(INV_D)$ condition. Then there is a null set $N\subset\Omega$ such that for every $x\in\Omega\setminus N$ and every open set $G\subset\rn$, $f(x)\in G$ there is $R>0$ such that for every $r\in(0,R)$ we can find a good cuboid $Q$ that satisfies
\[
\mathcal{J}_f(Q)=|\im_T(f,Q)|,~\im_T(f,Q)\subset G~\text{and}~Q(x,r)\subset Q\subset Q(x,2r).
\]
Particularly, we can find a Vitali covering of $\Omega\setminus N$ by these cuboids.
\end{lemma}

\begin{proof}
Note that $(INV_D)$ condition and Theorem 1.2 imply that for a.e. good cuboid we have
\eqn{aim}
$$ 	
\J_f(Q)=\int_{\rn}\deg(f,Q,y)\; dy=|\im_T(f,Q)|.
$$	

Define
\[
H(x)=\int_\Omega\frac{|f(x)-f(y)|^p}{|x-y|^{n+sp}}dy.
\]
Then $H\in L^1(\Omega)$ and we define set $N$ as $x\in\Omega$ that are not Lebesgue points of $H$ or $f$, or where $H(x)=+\infty$.

Now let $x\in\Omega\setminus N$ and $Q(x,2r)\subset\Omega$. For a coordinate index $i\in\{1,...,n\}$ we define
\[
S_{i,t}=Q(x,2r)\cap \{x_i=t\},
\]
then (analogously to Lemma \ref{lm-2})
\begin{equation}\label{slice}
\int_{x_i-2r}^{x_i+2r}[f]^p_{W^{s,p}(S_{i,t})}dt\leq C[f]^p_{W^{s,p}(Q(x,2r))}.
\end{equation}

By Chebyshev inequality and \ref{slice} we get
\begin{equation}\label{measurecheb}
|\{t\in(x_i-2r,x_i+2r): [f]^p_{W^{s,p}(S_{i,t})}\geq Cr^{-1}[f]^p_{W^{s,p}(Q(x,2r))}\}|\leq \frac{r}{4}.
\end{equation}
Therefore, by (\ref{measurecheb}) and Theorem \ref{changevar} we may choose $a_i\in (x_i-2r,x_i-r)$ and $b_i\in (x_i+r,x_i+2r)$ such that 
\[
[f]^p_{W^{s,p}(S_{i,a_i})}\leq Cr^{-1}[f]^p_{W^{s,p}(Q(x,2r))},~[f]^p_{W^{s,p}(S_{i,b_i})}\leq Cr^{-1}[f]^p_{W^{s,p}(Q(x,2r))} 
\]
and for cuboid $Q=\prod_{i=1}^n(a_i,b_i)$ we have
\[
\mathcal{J}_f(Q)=|\im_T(f,Q)|.
\]
The fractional Morrey inequality on each face gives us
\[\begin{aligned}
(\mathrm{diam}f(\partial Q))^p &\leq Cr^{sp-(n-1)}\sum_{\mathrm{face} F\subset\partial Q}[f]^p_{W^{s,p}(F)}\\
&\leq Cr^{sp-n}[f]^p_{W^{s,p}(Q(x,2r))}\\
&\leq Cr^{sp}\frac{1}{|Q(x,2r)|}\int_{Q(x,2r)} H(z)dz
\end{aligned}
\]
and the last term goes to zero as $r\to 0$ since $r^{sp}\to 0$ and $x$ is a Lebesgue point of $H$. 
Denoting $\mathrm{conv}$ the convex hull we now get $f(x)\in\im_T(f,Q)\cup f(\partial Q)\subset\mathrm{conv} f(\partial Q)$, and hence we can find $R>0$ such that $\im_T f(Q)\subset G$.
\end{proof}

\begin{lemma}\label{tech}
	Let $\Omega\subset \rn$ be a bounded domain, $1-\frac{1}{n}<s<1$, $p\in[n,\infty)$ and $sp>n-1$.  
	Let $f\in W^{s,p}(\Omega,\rn)$ satisfy $\mathcal{J}_f\geq 0$ and the $(INV_D)$ condition. Then for every good cuboid $Q\subset \Omega$ and every Borel set $A\subset\rn$ for $h=(\mathcal{J}_f)_a$ we have
	\begin{equation}\label{aha}
	\int_{Q\cap f^{-1}(A)}h(x)dx\leq |A|.
	\end{equation} 
	
	In particular, if $E\subset\rn$, $|E|=0$, then $h=(\mathcal{J}_f)_a=0$ a.e. on $f^{-1}(E)$. Moreover, for every $\epsilon>0$ we have that 
$$
\text{ for every  {measurable subset} } A\subset\rn\text{ with }|A|<\epsilon\text{ we have }\int_{f^{-1}(A)}h<\epsilon. 
$$
\end{lemma} 
\begin{proof}

Without loss of generality, let $A$ be of finite measure. Fix an open set $G\supset A$.  Lemma \ref{vitali} gives us a null set $N$ and a Vitali covering of $(Q\cap f^{-1}(A))\setminus N$ by cuboids $V$ with $\mathrm{im}_T(f,V)\subset G$ that satisfy
\[\mathcal J_f(V)=|\mathrm{im}_T(f,V)|.\]
The Vitali covering theorem provides us with a countable pairwise disjoint family $V_j\subset Q$ covering $Q\cap f^{-1}(A)$ up to a null set. 

We claim that the sets $\im_T f(V_j)$ are pairwise disjoint. Indeed, as $f$ is continuous on the boundary of good cuboids $Q$ and $V_j$, for any finite subfamily of $V_j$ we can divide $Q\setminus\bigcup V_j$ into finitely many good cuboids $W_i$ using the good hyperplanes containing faces of $V_j$. Then for $y\notin\bigcup_{j=1}^{k}f(\partial V_j)\cup\bigcup_{i=1}^{l}f(\partial W_i)$, by the additivity of the degree and the $(INV_D)$ condition (specifically nonnegativity of $\deg(f,W_i,y)$),
	\[
	\deg(f,Q,y)=\sum_{j=1}^{k}\deg(f,V_j,y)+\sum_{i=1}^{l}\deg(f,W_i,y)\geq\sum_{j=1}^{k}\deg(f,V_j,y).
	\]
	If $y\in \im_T(f,V_i)\cap \im_T(f,V_j)$ for some $i,j$, then $\deg(f,Q,y)\ge \sum_{j=1}^{k}\deg(f,V_j,y)\ge 2$, which contradicts the $(INV_D)$ condition. 
	
	Hence
\[
\int_{Q\cap f^{-1}(A)}hdx\leq \sum_j\int_{V_j}h dx\leq \sum_j \mathcal{J}_f(V_j)=\left|\bigcup_j \im_T(f,V_j)\right|\leq |G|
\]
and by the outer regularity of Lebesgue measure we obtain 
\[
\int_{Q\cap f^{-1}(A)}hdx\leq |A|.
\]

To prove the moreover part we take a countable cover $\Omega=\bigcup Q_j$ by good cuboids and make it into a disjoint partition $\bigcup B_j$. We define a Borel measure on the target by
\[
\nu_j(A)=\int_{B_j\cap f^{-1}(A)} hdx.
\]
Note that $0\leq \nu_j\leq \mathcal{L}^n$ by (\ref{aha}). By Theorem \ref{injective} there is a Borel null set $Y$ such that every $y\notin Y$ has at most one preimage. Then the sets $S_j=f(B_j)$ are measurable and satisfy $S_i\cap S_j\subset Y$ for $i\neq j$. Choose Borel sets $C_j\supset S_j$ with $|C_j\setminus S_j|=0$ and put

\[
D_j=C_j\setminus \bigcup_{i<j}C_i.
\]
The sets $D_j$ are pairwise disjoint and the measure $\nu_j$ is concentrated on $C_j$ and thus also on $D_j$. Hence, for any Borel set $A\subset \rn$ we have

\[
\int_{f^{-1}(A)}h=\sum_j\nu_j(A)=\sum_j\nu_j(A\cap D_j)\leq \sum_j|A\cap D_j|\leq|A|
\] 
and the claim of moreover part follows. 

\end{proof}

\begin{proof}[Proof of Theorem \ref{main}]
	Theorem \ref{main} now follows easily from Theorem \ref{injective} and Lemma \ref{tech} which implies that preimage of the null noninjectivity set must be null. 
\end{proof}

\begin{thm}\label{ttt}
Let $\Omega\subset \rn$ be a domain, $1-\frac{1}{n}<s<1$, $p\in[n,\infty)$ and $sp>n-1$.  
	Let $f\in W^{s,p}(\Omega,\rn)$ satisfy $\mathcal{J}_f\geq 0$ and the $(INV_D)$ condition. 
Then 
$$
(\mathcal{J}_f)_a(Q)=\int_Q h=|f(Q\setminus N)|\text{ for every good cuboid }Q\subset\subset \Omega
$$
where $N$ is the null set so that $f$ satisfies Lusin $(N)$ condition on $\Omega\setminus N$, see Lemma \ref{Nset}.
\end{thm} 
\begin{proof}
{Recall that for a.e. cuboid $Q$ we know that $f|_{\partial Q}\in W^{s,p}$, $|f(\partial Q)|=0$} and we have \eqref{aim} for it. We know that a.e. good cuboid $Q$ has these properties. 
We fix a good cuboid $Q$ of sidelengths between $r$ and $2r$ - it is clear that it is enough to prove the statement for such cuboids.  
Since the assertion is local, we may assume that $\mathcal{J}_f(\Omega)<\infty$ and
$|f(\Omega\setminus N)|<\infty$. 

We fix $\epsilon>0$ and a compact set $K\subset f(Q\setminus N)$ so that 
$$
|f(Q\setminus N)\setminus K|<\epsilon, 
$$ 
{then Lemma \ref{tech} implies that}
\eqn{bylemma}
$$
\int_{f^{-1}(f(Q\setminus N)\setminus K)}h<\epsilon. 
$$
We know that the support of $(\mathcal{J}_f)_s$ has zero measure so there is a null set 
$S\subset\Omega$ so that $(\mathcal{J}_f)_s(\Omega\setminus S)=0$. Since  $(\mathcal{J}_f)_s$ is a Radon measure, we can find a compact subset $\tilde K\subset S$ such that
\begin{equation}\label{eq3}
(\mathcal{J}_f)_s(\Omega\setminus \tilde K)<\epsilon.
\end{equation}
Since $(\mathcal{J}_f)_a$ is absolutely continuous with respect to the Lebesgue measure and $f$ satisfies the Lusin $(N)$ condition on $\Omega\setminus N$, there exists a small enough $\eta>0$ such that for every measurable subset 
\eqn{chooseeta}
$$
E\subset\Omega\setminus N\text{ with }|E|<\eta, \text{ we have } \int_Eh(x)dx<\epsilon\ {\rm and}\ |f(E)|<\epsilon.
$$
It is clear that for $\delta>0$ small enough we have 
\eqn{choosedelta1}
$$
|K_\delta\setminus K|<\epsilon,\text{ where }
K_\delta:=\left\{y\in\rn: \dist(y, K)<\delta\right\}. 
$$

For each $k\in \en$ we divide our good cuboid $Q$ with sidelengths in $[r,2r]$ into $k^n$ small good subcuboids $\{Q_i: i=1, \cdots, k^n\}$ with side-length between $\frac{r}{2k}$ and $\frac{5r}{2k}$. It is not difficult to see that such a division into good subcuboids exists. We divide this set of cuboids $Q_i$ into the set of bad as 
$$
\begin{aligned}
\mathcal{B}=&\mathcal{B}_1\cup\mathcal{B}_2\cup\mathcal{B}_3
=\{Q_i:\ Q_i\cap \tilde{K}\neq \emptyset\}
\cup \{Q_i:\ \im_T(f,Q_i)\cap K=\emptyset\}\\
&\cup \{Q_i:\ \im_T(f,Q_i)\cap (\rn\setminus K_{\delta})\neq \emptyset\text{ and }\im_T(f,Q_i)\cap K\neq \emptyset\}.\\
\end{aligned} 
$$
We denote the rest of $Q_i$ as
\eqn{inside}
$$
\mathcal{G}=\{Q_i:\ Q_i\notin \mathcal{B}\}\text{ and we clearly have }\im_T(f,Q_i)\subset K_{\delta}\text{ for every }Q_i\in \mathcal{G}. 
$$
Since $\tilde K$ is a null compact set it is not difficult to see that we can find large enough $k_0$ such that for all $k\geq k_0$ we have 
\begin{equation}\label{area1}
\sum_{Q_i\in \mathcal{B}_1}|Q_i|=\sum_{Q_i\cap\tilde K\neq\emptyset}|Q_i|<\frac{\eta}{2}.
\end{equation}
By the definition of $\mathcal{B}_2$ (recall that by $(INV)$ we have 
$f(Q_i\setminus N)\subset \im_T(f,Q_i)$ up to a null set) we have 
\eqn{area2}
$$
\sum_{Q_i\in \mathcal{B}_2}|f(Q_i\setminus N)|\leq |f(Q\setminus N)\setminus K|<\epsilon
$$
and using \eqref{bylemma} moreover
\eqn{area22}
$$
\sum_{Q_i\in \mathcal{B}_2}\int_{Q_i}h<\epsilon. 
$$
Now, we estimate the number of bad cubes in $\mathcal{B}_3$. 
Since $\im_T(f,Q_i)$ intersects both $K$ and $\rn\setminus K_\delta$ and $f|_{\partial Q_i}$ is continuous we get with the help of $(INV)$ condition that $\osc_{Q_i}f\geq \delta$. By fractional Sobolev embedding on the $(n-1)$-dimensional set $\partial Q_i$ \eqref{emb} we have 
(here $r_i\approx \frac{r}{k}$) 
$$
\delta\leq {\rm osc}_{Q_i}f\leq{\rm osc}_{\partial Q_i}f\leq C r_i^{s-\frac{n-1}{p}}[f]_{W^{s,p}(\partial Q_i)}
$$
and similar inequality holds on a.e. $\partial (tQ_i)$ for $t\in[1,2]$.  
By raising this inequality to power $p$ and then integrating over $[r_i,2r_i]$ we get using analogy of Lemma \ref{lm-2}
$$
\delta^p r_i\leq C r_i^{sp-(n-1)}[f]^p_{W^{s,p}(2Q_i)}.\\
$$
We sum over $Q_i\in \mathcal{B}_3$, use $r_i\approx \frac{r}{k}$ and since $2Q_i$ have bounded overlap we get
$$
\delta^p \# \mathcal{B}_3\leq C\left(\frac{r}{k}\right)^{sp-n}\leq C k^{n-sp} r^{sp-n}.
$$
Now we fix $k\geq k_1$ large enough so that 
\eqn{area3}
$$
\sum_{Q_i\in \mathcal{B}_3}|Q_i|\leq  C\Bigl(\frac{r}{k}\Bigr)^n \# \mathcal{B}_3
\leq C\delta^{-p}k^{-sp} r^{sp}<\frac{\eta}{2}. 
$$
By combining \eqref{area1}, \eqref{area3}, \eqref{chooseeta}, \eqref{area2} and \eqref{area22} we obtain (by $(INV)$  
$f(Q_i\setminus N)\subset \im_T(f,Q_i)$ up to a null set) 
\begin{equation} \label{eq:conditionN}
\int_{\bigcup_{Q_i\in\mathcal{B}}Q_i}h(x)dx<2\epsilon\ {\rm and}\ \Bigl|f\Bigl(\bigcup_{Q_i\in\mathcal B}Q_i\setminus N\Bigr)\Bigr|<2\epsilon.
\end{equation}

We claim that the sets $f(Q_i\setminus N)$ are essentially pairwise disjoint. Indeed, as $f$ is continuous on the boundaries of good cuboids $Q$ and $Q_i$, for $y\notin\bigcup_{i=1}^{k^n}f(\partial Q_i)$, by the additivity of the degree and the $(INV_D)$ condition,
	\[
	\deg(f,Q,y)=\sum_{i=1}^{k^n}\deg(f,Q_i,y).
	\]
	If $y\in \im_T(f,Q_i)\cap \im_T(f,Q_j)$ for some $i,j$, then $\deg(f,Q,y)\ge \sum_{i=1}^{k^n}\deg(f,Q_i,y)\ge 2$, which contradicts the $(INV_D)$ condition. And we know that $|f(\partial Q_i)|=0$ and $|f(Q_i\setminus N)\setminus\im_T(f,Q_i)|=0$, the claim follows.
	
From (\ref{eq:conditionN}) we thus obtain
\eqn{qqqqq}
$$
\Bigl||f(Q\setminus N)|-\sum_{Q_i\in\mathcal{G}}|f(Q_i\setminus N)|\Bigr|\leq \sum_{Q_i\in\mathcal{B}}|f(Q_i\setminus N)|<2\epsilon. 
$$
Similarly we obtain using \eqref{aim}, definition of $\mathcal{B}_1$ and \eqref{eq3}
\eqn{qqqq}
$$
\begin{aligned}
\Bigl|\int_Q h-\sum_{Q_i\in\mathcal{G}}|\im_T(f,Q_i)|\Bigr|&\leq  \sum_{Q_i\in\mathcal{B}}\int_{Q_i}h
+\Bigl|\sum_{Q_i\in\mathcal{G}}\int_{Q_i}h-\sum_{Q_i\in\mathcal{G}}|\im_T(f,Q_i)|\Bigr|\\
&\leq 2\epsilon+\sum_{Q_i\in\mathcal{G}}(\mathcal{J}_f)_s(Q_i)\leq 2\epsilon+(\mathcal{J}_f)_s(\Omega\setminus \tilde{K})<C\epsilon.\\
\end{aligned}
$$
Now we can use \eqref{inside}, \eqref{choosedelta1} and $K\subset f(Q\setminus N)$ to obtain 
$$
\begin{aligned}
\sum_{Q_i\in\mathcal{G}}|f(Q_i\setminus N)|&\leq \sum_{Q_i\in\mathcal{G}}|\im_T(f,Q_i)|\leq |K_{\delta}|\leq |K|+\epsilon
\leq \sum_{i} |f(Q_i\setminus N)|+\epsilon\\
&= \sum_{Q_i\in\mathcal{G}}|f(Q_i\setminus N)|+\sum_{Q_i\in\mathcal{B}}|f(Q_i\setminus N)|+\epsilon
\leq \sum_{Q_i\in\mathcal{G}}|f(Q_i\setminus N)|+3\epsilon\\
\end{aligned}
$$
and this sandwich estimate implies 
$$
\Bigl|\sum_{Q_i\in\mathcal{G}}|f(Q_i\setminus N)|-\sum_{Q_i\in\mathcal{G}}|\im_T(f,Q_i)|\Bigr|<C\epsilon 
$$
and our conclusion follows using \eqref{qqqqq} and \eqref{qqqq}. 
\end{proof}

\begin{remark}
It follows that under the assumption of Theorem \ref{ttt} we know at Lebesgue points of $h$ our $h$ equals to a volume derivative
$$
h(x)=\lim_{r\to 0}\frac{\int_{Q(x,r)}h}{|Q(x,r)|}=\lim_{r\to 0}\frac{|f(Q(x,r)\setminus N)|}{|Q(x,r)|}. 
$$
\end{remark}

\section{Conditions $(INV)$ and $(INV)_D$ are different for fractional Sobolev spaces with $\J_f>0$}\label{counterexample}

In this section, for a mapping $h$, we write \(h=(h^1,h^2)\), where \(h^1\) and \(h^2\) denote the component functions of \(h\). And if $h\in BV(\Omega, \R^2)$, then we denote its distributional derivative by $\partial_j h^i$, which is actually a signed Radon measure on $\Omega$. And let $Dh^i=(\partial_1 h^i,\partial_2 h^i)$.

\prt{Lemma}
\begin{proclaim}\label{lemmamain}
\label{zeropoint}
	Let $h\in BV(\Omega,\R^2)\cap L^\infty(\Omega,\R^2)$, then for every $x\in \Omega$ and $i,j\in\{1,2\}$, we have 
	\[
	|\partial_i h^j|(\{x\})=0.
	\]
\end{proclaim}
\begin{proof}
	Let $x\in\Omega$ and $r>0$ such that $B(x,2r)\subset\Omega$. For a smooth cut-off function $0\le\varphi_r\le1$ equal to one on $B(x,r)$, supported in $B(x,2r)$, and satisfying $|\partial_i \varphi_r|\le C/r$, integration by parts gives
	\[
	\left|\int_\Omega\varphi_r\,d(\partial_ih^j)\right|
	=\left|\int_\Omega\partial_i \varphi_r\ h^j\, dx\right|
	\le \|h^j\|_\infty\int_\Omega|\partial_i\varphi_r|\,dx
	\le C\|h^j\|_\infty r.
	\]
	As $r$ approaches $0^+$, the left-hand side converges to $|\partial_ih^j|(\{x\})$, the right-hand converges to $0$, so there is no atom at $x$.
\end{proof}

In the counterexample below we use for simplicity the $(INV)$ condition with respect to balls and not with respect to cuboids as in the rest of the paper. This difference is only technical and there would be no major difference in using cuboids. 

The example is possible in fractional Sobolev spaces because they allow certain singular variations, such as those generated by the Cantor function, which are excluded in $W^{1,p}$ by the ACL property.

\prt{Theorem}
\begin{proclaim}
\label{thm:counterexample}
Fix $0<s<1$, $1<p<\infty$, and $1<sp<2$. There is a bounded mapping $f:\Omega=(-4,4)^2\to\R^2$ with the following properties.
\begin{enumerate}[label=(\roman*),leftmargin=*]
\item $f\in W^{s,p}(\Omega;\R^2)\cap BV(\Omega;\R^2)$ and is continuous on $\Omega\setminus\{a,b\}$, where $a=(-1,0)$ and $b=(1,0)$.
\item For every ball $B\subset\subset\Omega$ whose boundary avoids $a,b$, $f$ satisfies $(INV)$ on $B$, hence $f$ satisfies $(INV)$.
\item $f$ is 1-1 almost everywhere, i.e. there is a null set $Z$ such that $f$ is injective on $\Omega\setminus Z$. 
\item Its distributional Jacobian is
\[
 \mathcal J_f=q\,\LL^2,\qquad q\in L^\infty(\Omega),\qquad q>0\quad\text{almost everywhere.}
\]
In particular it is strictly positive on every nonzero nonnegative test function.
\item For every ball $B\subset\subset\Omega$ whose boundary avoids $a,b$, we further have
\[
\int_{\R^2}\deg(f,B,y)\,dy\ge 0.
\]
\item For the concentric balls $B_1=B(a,1/4)$ and $B_2=B(a,5/2)$,
\[
 \overline B_1\subset B_2,\qquad \operatorname{im}_T(f,B_1)\not\subset\operatorname{im}_T(f,B_2).
\]
The degree on $B_1$ takes values in $\{-1,0,1\}$, nevertheless the degree on $B_2$ takes only the values in $\{0,1\}$ away from its boundary image.
\end{enumerate}
\end{proclaim}

\begin{proof}
We first construct the mapping. Let
\[
 D_+=B((-3,0),1),\qquad D_-=B((3,0),1),
\]
and join their nearest boundary points by the segment $[-2,2]\times\{0\}$. Write $\Gamma$ for the union of the two circles and this segment. Choose a piecewise smooth Lipschitz loop $\gamma:[0,1]\to\Gamma$ (see Figure~\ref{fig:gamma}), based at $(0,0)$, which follows these six successive paths:
\begin{enumerate}[label=\arabic*.,leftmargin=*]
\item from $(0,0)$ to $(-2,0)$ along the segment;
\item once counterclockwise around $\partial D_+$;
\item back to $(0,0)$ along the segment;
\item from $(0,0)$ to $(2,0)$ along the segment;
\item once clockwise around $\partial D_-$;
\item back to $(0,0)$ along the segment.
\end{enumerate}
Each path is parametrized at constant speed on an interval of length $1/6$. Thus its winding number is 
\begin{equation}\label{eq:winding}
 w(y):=\wind(\gamma,y)=\chi_{D_+}(y)-\chi_{D_-}(y)
 \qquad(y\notin\Gamma).
\end{equation}

\begin{figure}[htbp]
	\centering
	\begin{tikzpicture}[x=1.35cm,y=1.35cm,font=\small,>=Stealth]
		\fill[gray!8] (-3,0) circle[radius=1];
		\fill[gray!8] (3,0) circle[radius=1];
		\draw[line width=.8pt] (-2,0) -- (2,0);
		\draw[line width=.9pt,postaction={decorate},decoration={markings,mark=at position .125 with {\arrow{Stealth}},mark=at position .625 with {\arrow{Stealth}}}] (-2,0) arc[start angle=0,end angle=360,radius=1];
		\draw[line width=.9pt,postaction={decorate},decoration={markings,mark=at position .125 with {\arrow{Stealth}},mark=at position .625 with {\arrow{Stealth}}}] (2,0) arc[start angle=180,end angle=-180,radius=1];
		
		\draw[->,line width=.65pt] (-.35,.13) -- node[above] {$1$} (-1.65,.13);
		\draw[->,line width=.65pt] (-1.65,-.13) -- node[below] {$3$} (-.35,-.13);
		\draw[->,line width=.65pt] (.35,.13) -- node[above] {$4$} (1.65,.13);
		\draw[->,line width=.65pt] (1.65,-.13) -- node[below] {$6$} (.35,-.13);
		
		\fill (0,0) circle[radius=1.3pt];
		\fill (-2,0) circle[radius=1pt];
		\fill (2,0) circle[radius=1pt];
		\node[below=7pt] at (0,0) {$(0,0)$};
		\node[below=5pt] at (-2,0) {$(-2,0)$};
		\node[below=5pt] at (2,0) {$(2,0)$};
		\node at (-3,.22) {$D_+$};
		\node at (-3,-.22) {$w=+1$};
		\node at (3,.22) {$D_-$};
		\node at (3,-.22) {$w=-1$};
	\end{tikzpicture}
	\caption{The loop $\gamma$.}
	\label{fig:gamma}
\end{figure}
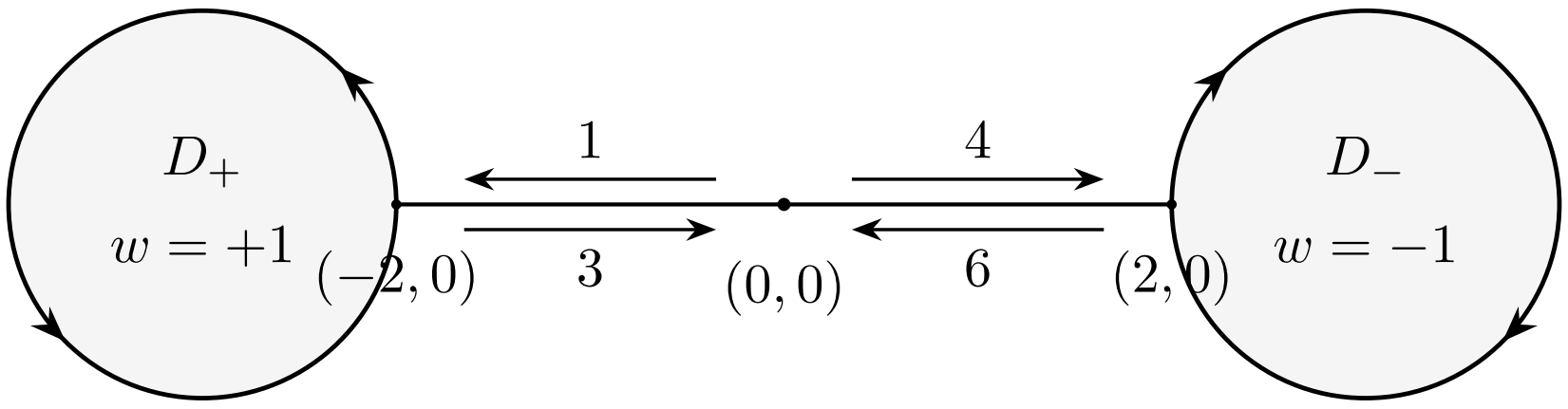

Next we construct a Cantor-type set. Choose
\[
\max\{s,1/2\}<\alpha<1.
\]
Starting from $[0,1]$, at each step retain the two closed endpoint subintervals of every remaining interval, each of relative length $2^{-1/\alpha}$. Let $K$ be the intersection of the resulting sets. 

Define $\C$ as the Cantor function corresponding to $K$, i.e. as the uniform limit of the continuous nondecreasing piecewise affine functions which are constant on the gaps removed so far and increase by $2^{-n}$ across each level-$n$ retained interval. Then $\C(0)=0$, $\C(1)=1$, and $\C$ is constant on every complementary interval of $K$. To verify its H\"older continuity, choose $n\ge0$ such that $2^{-(n+1)/\alpha}<|x-y|\le2^{-n/\alpha}$. The interval between $x$ and $y$ meets at most two level-$n$ retained intervals, so
\begin{equation}\label{ineq:alpha-holder}
|\C(x)-\C(y)|\le 2^{1-n}\le4|x-y|^\alpha,
\end{equation}
thus $\C$ is $\alpha$-H\"older. Since every value attained on a complementary interval is also attained at its endpoints, we have
\[
|K|=0,\qquad \C(K)=[0,1].
\]
Enumerate the complementary intervals of $K$ as $I_j=(u_j,v_j)$, put $\ell_j=v_j-u_j$, and let $c_j$ be the constant value of $\C$ on $I_j$. Set $z_j=\gamma(c_j)$ and 
\begin{equation}\label{eq:g}
g=\gamma\circ \C.
\end{equation}

Fix $0<w_0<\pi/4$. We choose the parameters $\varepsilon_{L_j}=\varepsilon_{R_j}$, $\theta_{L_j}$, $\theta_{R_j}$, $\varepsilon_0$, and $\theta_0$ small enough later. 
We define the following small loops as (see Figure~\ref{fig:global-lobes}) 
\begin{equation}\label{eq:lobeL}
 \delta_{L_j}(\tau)=\varepsilon_{L_j}\sin(\pi\tau)
  \bigl(\cos(\theta_{L_j}+w_0\tau),\sin(\theta_{L_j}+w_0\tau)\bigr),
 \qquad 0\le\tau\le1,
\end{equation}
\begin{equation}\label{eq:lobeR}
	\delta_{R_j}(\tau)=\varepsilon_{R_j}\sin(\pi\tau)
	\bigl(\cos(\theta_{R_j}-w_0\tau),\sin(\theta_{R_j}-w_0\tau)\bigr),
	\qquad 0\le\tau\le1,
\end{equation}
\begin{equation}\label{eq:lobe0}
	\delta_{0}(\tau)=\varepsilon_{0}\sin(\pi\tau)
	\bigl(\cos(\theta_{0}-w_0\tau),\sin(\theta_{0}-w_0\tau)\bigr),
	\qquad 0\le\tau\le1, 
\end{equation}
 and we define loops $L_{Lj},L_{Rj}$ based at $z_j$, parametrized by $z_j+\delta_{L_j}$ and $z_j+\delta_{R_j}$, and $L_0$ based at $(0,0)$, parametrized by $\delta_0$. The loops $L_{Lj}$ ( resp. $L_{Rj}$) come from $z_j$ and have size $\varepsilon_{L_j}$ (resp. $\varepsilon_{R_j}$) in the direction of angles between $\theta_{L_j}$ and $\theta_{L_j}+w_0$ (resp. $\theta_{R_j}-w_0$ and $\theta_{R_j}$). 

The plateau values $c_j$ are distinct dyadic rationals. At most four loops share a bridge base (including $L_0$ at $(0,0)$), and at most two share a circle base. Since $4w_0<\pi$, we can reserve closed angular sectors of opening $w_0$ at each base $z_j$, meeting only at $z_j$ and lying locally outside $\overline D_+\cup\overline D_-\cup\Gamma$ except at $z_j$. Choose the angles $\theta_0$,  $\theta_{L_j}$ and $\theta_{R_j}$ in the formulas accordingly, choose $\varepsilon_0$ small enough so that $\delta_0$ is $1$-Lipschitz and the closure of its enclosed domain lies in its reserved sector and meets $\overline D_+\cup\overline D_-\cup\Gamma$ only at $(0,0)$, and choose $0<\varepsilon_{L_j}=\varepsilon_{R_j}<2^{-j}\ell_j$ successively small enough that the closures of all enclosed domains meet only at shared base points and meet $\overline D_+\cup\overline D_-\cup\Gamma$ only at their bases (see Figure~\ref{fig:global-lobes}) . 

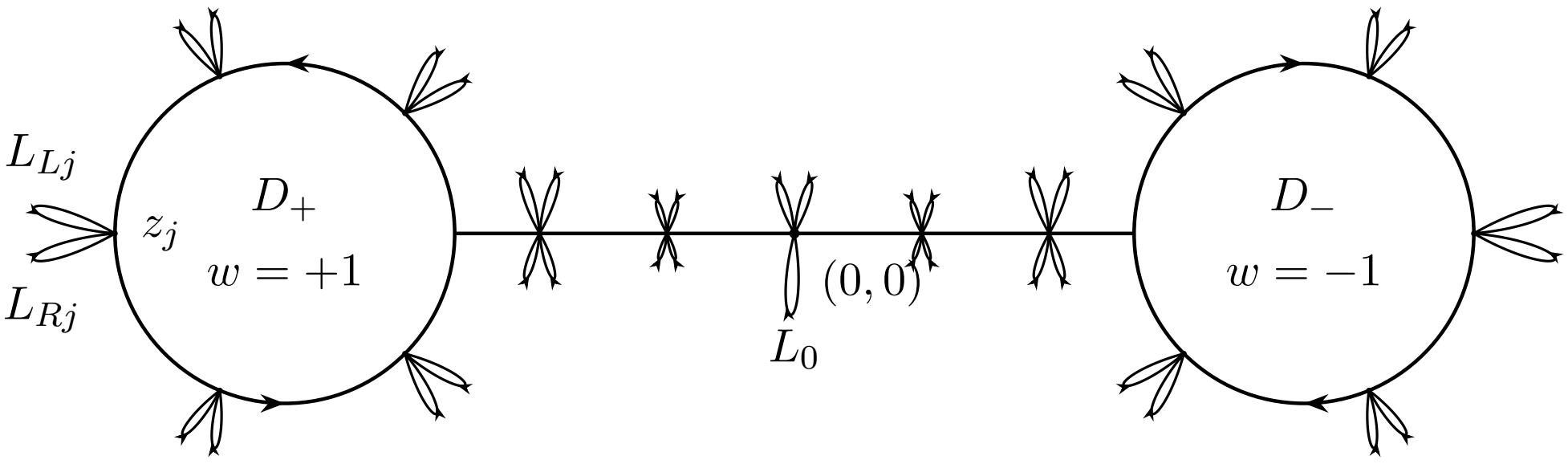
\begin{figure}[htbp]
	\centering
	\begin{tikzpicture}[x=1.4cm,y=1.4cm,font=\small,color=black,maincurve/.style={line width=.85pt,postaction={decorate},decoration={markings,mark=at position .25 with {\arrow{Stealth[length=2mm]}},mark=at position .75 with {\arrow{Stealth[length=2mm]}}}},lobe/.style={line width=.6pt,line join=round,postaction={decorate},decoration={markings,mark=at position .56 with {\arrow{Stealth[length=1.2mm]}}}}]
		
		\def\drawlobe#1#2#3#4#5{\draw[lobe] plot[domain=0:1,samples=51,variable=\t] ({#1+(#3)*sin(180*\t)*cos((#4)+(#5)*\t)},{#2+(#3)*sin(180*\t)*sin((#4)+(#5)*\t)}) -- cycle;}
		\def\drawlobepair#1#2#3#4{\drawlobe{#1}{#2}{#3}{#4-30}{25}\drawlobe{#1}{#2}{#3}{#4+30}{-25}\fill ({#1},{#2}) circle[radius=.65pt];}
		
		\draw[line width=.85pt] (-2,0)--(2,0);
		\draw[maincurve] (-2,0) arc[start angle=0,end angle=360,radius=1];
		\draw[maincurve] (2,0) arc[start angle=180,end angle=-180,radius=1];
		
		\foreach \a/\e in {45/.40,112.5/.36,180/.50,247.5/.34,315/.40}{\drawlobepair{-3+cos(\a)}{sin(\a)}{\e}{\a}}
		\foreach \a/\e in {0/.50,67.5/.36,135/.40,225/.40,292.5/.34}{\drawlobepair{3+cos(\a)}{sin(\a)}{\e}{\a}}
		
		\foreach \x/\e in {-1.5/.35,-.75/.20,.75/.20,1.5/.35}{\drawlobepair{\x}{0}{\e}{90}\drawlobepair{\x}{0}{.8*\e}{270}}
		
		\drawlobepair{0}{0}{.32}{90}
		\drawlobe{0}{0}{.48}{280}{-25}
		\fill (0,0) circle[radius=1.2pt];
		
		\node at (-3,.20) {$D_+$};
		\node at (-3,-.23) {$w=+1$};
		\node at (3,.20) {$D_-$};
		\node at (3,-.23) {$w=-1$};
		\node[below right=2pt] at (0,0) {$(0,0)$};
		\node at (0,-.68) {$L_0$};
		\node[right=2pt] at (-4,0) {$z_j$};
		\node at (-4.43,.45) {$L_{Lj}$};
		\node at (-4.43,-.45) {$L_{Rj}$};
		
	\end{tikzpicture}
	\caption{Global schematic of $\Gamma$ and the attached loops. Only finitely many representative loops are shown. }
	\label{fig:global-lobes}
\end{figure}

Split the source domain $\Omega=(-4,4)^2$ into
\[
 H_L=\{x_1<-1\}\cap\Omega,\quad
 S=\{-1<x_1<1\}\cap\Omega,\quad
 H_R=\{x_1>1\}\cap\Omega.
\]
On $H_L$ use polar coordinates about $a=(-1,0)$ and set
\begin{align}\label{polar1}
 r=r(x)=|x-a|,\qquad \theta\in(\pi/2,3\pi/2),\qquad
 t=t(x)=\frac{\theta-\pi/2}{\pi}.
\end{align}
On $H_R$ use polar coordinates about $b=(1,0)$ and set
\begin{align}\label{polar2}
 r=r(x)=|x-b|,\qquad \theta\in(-\pi/2,\pi/2),\qquad
 t=t(x)=\frac{\pi/2-\theta}{\pi}.
\end{align}
Thus $t$ increases from $0$ to $1$ with the positively oriented angle on the left and decreases from $1$ to $0$ on the right. Recall \eqref{eq:g}, \eqref{eq:lobeL} and \eqref{eq:lobeR} and we define on $H_L\cup H_R$ 
(see Fig. \ref{fig:f-construction})
\begin{equation}\label{eq:fside}
 f(x)=
 \begin{cases}
  g(t),&t\in K,\\
  z_j+\frac r5 \delta_{Lj}((t-u_j)/\ell_j),&x\in H_L,\ t\in I_j,\\
  z_j+\frac r5 \delta_{Rj}((t-u_j)/\ell_j),&x\in H_R,\ t\in I_j.
 \end{cases}
\end{equation}
Note that on $H_L$ our $t$ from \eqref{polar1} comes from $0$ to $1$ so $g(t)$ part of $f$ runs along the loop $\gamma$ from Fig \ref{fig:gamma} on each halfcircle in $H_L$. Similarly on $H_R$ our $t$ from \eqref{polar2} comes from $1$ to $0$ so $g(t)$ part of $f$ runs in the opposite direction along the loop $\gamma$ from Fig \ref{fig:gamma} on each halfcircle in $H_R$. 

Put $U_{\nu_j}=\{x\in H_\nu:t(x)\in I_j, r>0\}$, where $\nu=L,R$ (see Fig. \ref{fig:f-construction}). 
As $g$ is constant on each interval $(u_j,v_j)$ and $0<r<5$ in either half-domain, \eqref{eq:fside} maps each sector in $H_L$ with $t\in(u_j,v_j)$ (i.e. sector inside $U_{L_j}$ or $U_{R_j}$) into the Jordan domain enclosed by $L_{L_j}$, and similarly on $H_R$. Since  $\varepsilon_{L_j}=\varepsilon_{R_j}<2^{-j}\ell_j$ it is easy to see that $f$ is $1$-Lipschitz on each $U_{L_j}$ and $U_{R_j}$. 

On $S$ we put
\begin{equation}\label{eq:fstrip}
 f(x_1,x_2)=\frac{x_2+4}{8}\delta_0((x_1+1)/2).
\end{equation}
Finally put $f=(0,0)$ on $\{x_1=\pm1\}\cap\Omega$, including at $a,b$.

\begin{figure}[htbp]
	\centering
	\resizebox{\linewidth}{!}{%
		\begin{tikzpicture}[x=1cm,y=1cm,font=\small,text=black,draw=black,line cap=round,line join=round,>=Stealth,outline/.style={line width=.65pt},direction/.style={line width=.5pt,-{Stealth[length=1.7mm]}},circleloop/.style={line width=.8pt,postaction={decorate},decoration={markings,mark=at position .25 with {\arrow{Stealth[length=1.7mm]}},mark=at position .75 with {\arrow{Stealth[length=1.7mm]}}}},lobeloop/.style={line width=.55pt,postaction={decorate},decoration={markings,mark=at position .58 with {\arrow{Stealth[length=1.2mm]}}}}]
			
			\def\drawlobe#1#2#3#4#5#6{\path[#6] plot[domain=0:1,samples=65,variable=\t] ({#1+(#3)*sin(180*\t)*cos((#4)+(#5)*\t)},{#2+(#3)*sin(180*\t)*sin((#4)+(#5)*\t)}) -- cycle; \draw[lobeloop] plot[domain=0:1,samples=65,variable=\t] ({#1+(#3)*sin(180*\t)*cos((#4)+(#5)*\t)},{#2+(#3)*sin(180*\t)*sin((#4)+(#5)*\t)}) -- cycle;}
			\def\drawpair#1#2#3#4{\drawlobe{#1}{#2}{#3}{#4-40}{32}{fill=white}\drawlobe{#1}{#2}{#3}{#4+40}{-32}{fill=white}\fill ({#1},{#2}) circle[radius=.6pt];}
			
			\node[anchor=base,font=\normalsize] at (2.9,7.95) {\textbf{Source:} $\Omega=(-4,4)^2$};
			\node[anchor=base,font=\normalsize] at (11.55,7.95) {\textbf{Target:} $\mathbb R^2$};
			
			\begin{scope}[shift={(2.9,4.7)},x=.68cm,y=.68cm]
				\path[pattern=vertical lines,pattern color=black] (-1,-4) rectangle (1,4);
				
				\begin{scope}
					\clip (-4,-4) rectangle (4,4);
					
					\foreach \ta/\tb in {.064/.096,.304/.336,.4/.6,.664/.696,.76/.84,.904/.936}{\draw[line width=.35pt] (-1,0) -- ++({90+180*\ta}:10); \draw[line width=.35pt] (-1,0) -- ++({90+180*\tb}:10); \draw[line width=.35pt] (1,0) -- ++({90-180*\ta}:10); \draw[line width=.35pt] (1,0) -- ++({90-180*\tb}:10);}
					
					\path[pattern=north west lines,pattern color=black] (-1,0) -- ++(118.8:10) arc[start angle=118.8,end angle=133.2,radius=10] -- cycle;
					\path[pattern=north east lines,pattern color=black] (1,0) -- ++(61.2:10) arc[start angle=61.2,end angle=46.8,radius=10] -- cycle;
					\draw[outline] (-1,0) -- ++(118.8:10);
					\draw[outline] (-1,0) -- ++(133.2:10);
					\draw[outline] (1,0) -- ++(61.2:10);
					\draw[outline] (1,0) -- ++(46.8:10);
				\end{scope}
				
				\draw[outline] (-4,-4) rectangle (4,4);
				
				\draw[line width=.65pt] (-1,-4) -- (-1,4);
				\draw[line width=.65pt] (1,-4) -- (1,4);
				
				\draw[draw=black,densely dashed,line width=.65pt] (-4,2) -- node[pos=.94,below=2pt,fill=white,inner sep=1pt] {$L_1$} (4,2);
				\draw[draw=black,densely dashed,line width=.65pt] (-2,-4) -- node[pos=.96,left,fill=white,inner sep=1pt] {$L_2$} (-2,4);
				\node[fill=white,inner sep=2pt] at (-2.9,2.6) {$U_{Lj}$};
				\node[fill=white,inner sep=2pt] at (2.9,2.6) {$U_{Rj}$};
				\node[fill=white,inner sep=2pt] at (0,2.6) {$S$};
				\node[fill=white,inner sep=2pt] at (-2.65,-2.8) {$H_L$};
				\node[fill=white,inner sep=2pt] at (2.65,-2.8) {$H_R$};
				\fill (-1,0) circle[radius=1.5pt];
				\fill (1,0) circle[radius=1.5pt];
				\node[fill=white,inner sep=1.5pt,anchor=north east] at (-1.08,-.08) {$a$};
				\node[fill=white,inner sep=1.5pt,anchor=north west] at (1.08,-.08) {$b$};
				
				\draw[direction] (-1,0) ++(100:1.15) arc[start angle=100,end angle=255,radius=1.15];
				\draw[direction] (1,0) ++(80:1.15) arc[start angle=80,end angle=-75,radius=1.15];
				\node[font=\scriptsize,fill=white,inner sep=1pt] at (-2.75,-.55) {$t$};
				\node[font=\scriptsize,fill=white,inner sep=1pt] at (2.75,-.55) {$t$};
				\node[anchor=north,font=\scriptsize] at (-1,-4.16) {$x_1=-1$};
				\node[anchor=north,font=\scriptsize] at (1,-4.16) {$x_1=1$};
			\end{scope}
			
			\draw[-{Stealth[length=2.3mm]},line width=.85pt] (5.96,4.7) -- node[above=3pt,font=\large] {$f$} (7.03,4.7);
			
			\begin{scope}[shift={(11.65,4.7)},x=.85cm,y=.85cm]
				\draw[line width=.8pt] (-2,0) -- (2,0);
				\draw[circleloop] (-2,0) arc[start angle=0,end angle=360,radius=1];
				\draw[circleloop] (2,0) arc[start angle=180,end angle=-180,radius=1];
				
				\foreach \a/\e in {60/.38,120/.35,240/.35,300/.38}{\drawpair{-3+cos(\a)}{sin(\a)}{\e}{\a}}
				\foreach \a/\e in {0/.42,60/.36,120/.34,240/.34,300/.36}{\drawpair{3+cos(\a)}{sin(\a)}{\e}{\a}}
				\foreach \x/\e in {-1.25/.38,1.25/.38}{\drawpair{\x}{0}{\e}{90}\drawpair{\x}{0}{\e}{270}}
				\drawpair{0}{0}{.46}{90}
				
				\drawlobe{-4}{0}{1.14}{140}{32}{pattern=north west lines,pattern color=black}
				\drawlobe{-4}{0}{1.14}{220}{-32}{pattern=north east lines,pattern color=black}
				\drawlobe{0}{0}{1.18}{286}{-32}{pattern=vertical lines,pattern color=black}

				\draw[draw=black,densely dashed,line width=.9pt] plot[domain=0:1,samples=101,variable=\t] ({-4+1.14*2/(5*cos(180*(.16+.08*\t)))*sin(180*\t)*cos(140+32*\t)},{1.14*2/(5*cos(180*(.16+.08*\t)))*sin(180*\t)*sin(140+32*\t)});
				\draw[draw=black,densely dashed,line width=.9pt] plot[domain=0:1,samples=101,variable=\t] ({-4+1.14*2/(5*cos(180*(.16+.08*\t)))*sin(180*\t)*cos(220-32*\t)},{1.14*2/(5*cos(180*(.16+.08*\t)))*sin(180*\t)*sin(220-32*\t)});
				
				\draw[draw=black,densely dashed,line width=.9pt] plot[domain=0:1,samples=101,variable=\t] ({.885*sin(180*\t)*cos(286-32*\t)},{.885*sin(180*\t)*sin(286-32*\t)});
				
				\draw[draw=black,densely dashed,line width=.9pt] plot[domain=0:1,samples=101,variable=\t] ({-4+1.14/(5*sin(180*(.16+.08*\t)))*sin(180*\t)*cos(140+32*\t)},{1.14/(5*sin(180*(.16+.08*\t)))*sin(180*\t)*sin(140+32*\t)});
				
				\node[text=black,anchor=west,fill=white,inner sep=1pt] at (.15,-.85) {$f(L_1\cap S)$};
				\draw[draw=black,line width=.4pt] (-3.9,1.7) -- (-4.354,.158);
				\node[text=black,anchor=south,fill=white,inner sep=2pt] at (-3.9,1.7) {$f(L_2\cap U_{L_j})$};

				\fill (-4,0) circle[radius=1.3pt];
				\fill (0,0) circle[radius=1.3pt];
				\node[anchor=west,inner sep=2pt,font=\scriptsize] at (-3.98,-.13) {$z_j$};
				\node at (-3,.23) {$D_+$};
	
				\node at (3,.23) {$D_-$};
		
				\node at (-4.82,.98) {$L_{Lj}$};
				\draw[line width=.4pt] (-4.76,.79) -- (-4.62,.47);
				\node at (-4.82,-.98) {$L_{Rj}$};
				\draw[line width=.4pt] (-4.76,-.79) -- (-4.62,-.47);
				\node[anchor=north] at (0,-1.33) {$L_0$};
			\end{scope}		
						
		\end{tikzpicture}%
	}
	\caption{Construction of $f$. The preimage of $L_{L_j}$ is $U_{L_j}$ and the preimage of $L_{R_j}$ is $U_{R_j}$. }
	\label{fig:f-construction}
\end{figure}
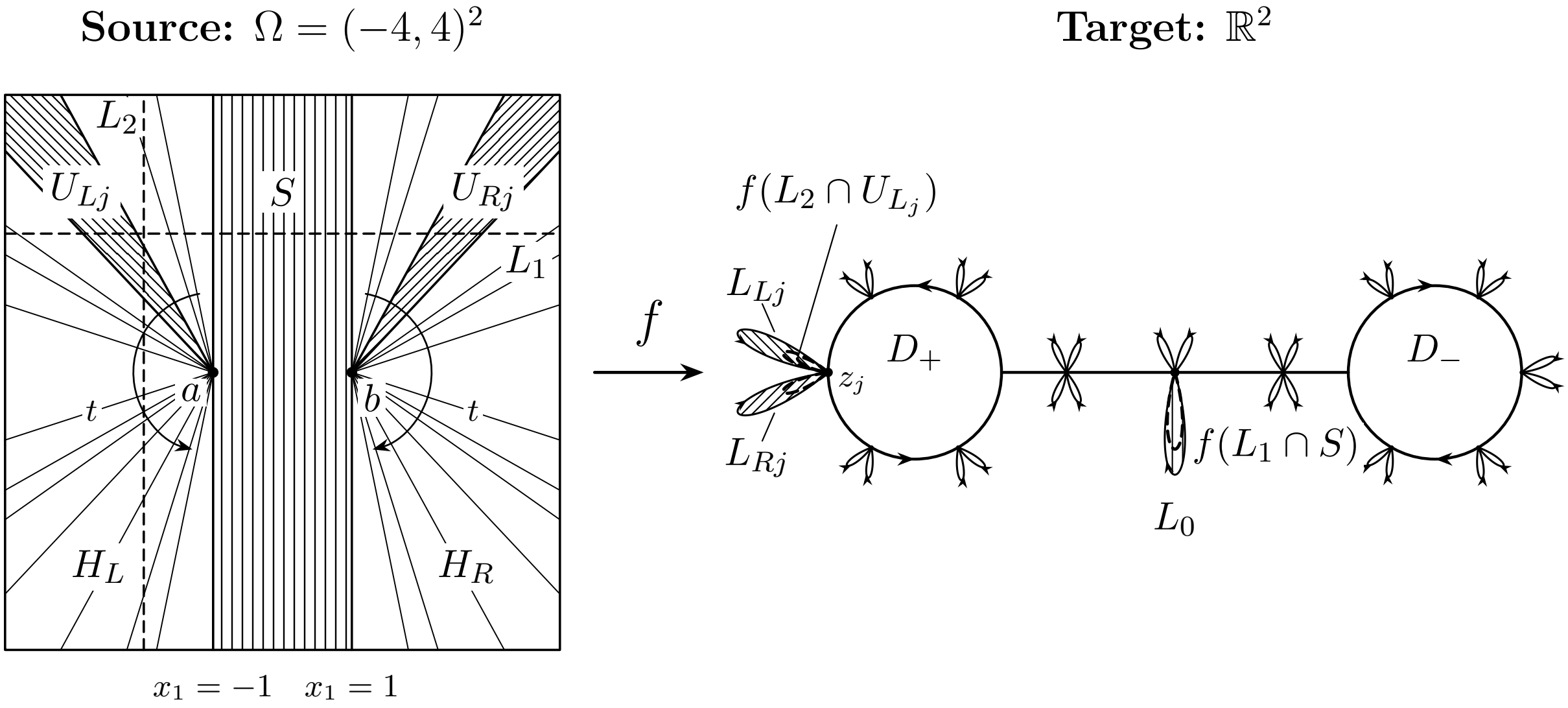

The endpoint values of all $\delta_{\nu_j}$ and $\delta_0$ are zero, so the formulas match on the sides of the sectors. Since $g(0)=g(1)=0$, they also match continuously across the two vertical interfaces away from $a,b$. Hence $f$ is continuous on $\Omega\setminus\{a,b\}$. Each open sector $\{(r,t)\in\Omega:t\in I_j\}$ maps diffeomorphically into its own target domain. The strip $S$ maps injectively onto the Jordan domain enclosed by $L_0$. These target domains are pairwise disjoint. The remaining source set
\begin{equation}\label{eq:sourceexception}
 Z=\{x\in H_L\cup H_R:t(x)\in K\}
    \cup\{x_1=\pm1\}
\end{equation}
has area zero, and $f(Z)\subset\Gamma$. Thus $f$ is injective on $\Omega\setminus Z$, and every target outside $\Gamma$ has at most one actual preimage.

Write $f(t,r)$ for the expression in polar coordinates. We claim that uniformly in $r$, the angular maps in \eqref{eq:fside} are $\alpha$-H\"older. We give the details on $H_L$; the $H_R$ case is identical. Since $g=z_j$ on $[u_j,v_j]$, for $t_1,t_2\in[u_j,v_j]$ we obtain from 
\eqref{eq:lobeL},  \eqref{eq:fside} and $\varepsilon_{L_j}\leq 2^{-j} \ell_j$ that 
\[
	|f(t_1,r)-f(t_2,r)|\le C \frac{\varepsilon_{L_j}}{\ell_j} |t_1-t_2|\leq C2^{-j}|t_1-t_2|^\alpha,
\]
Now suppose $t_1<t_2$ belong to distinct gaps $I_j$ and $I_k$, so that $v_j\le u_k$. As $f(v_j,r)=g(v_j)$ and $f(u_k,r)=g(u_k)$, combining the preceding estimate with the $\alpha$-H\"older continuity of $g$ (see \eqref{ineq:alpha-holder} and \eqref{eq:g}) gives
\[
\begin{aligned}
	|f(t_1,r)-f(t_2,r)|
	&\le |f(t_1,r)-g(v_j)|+|g(v_j)-g(u_k)|+|g(u_k)-f(t_2,r)|\\
	&\le C\bigl((v_j-t_1)^\alpha+(u_k-v_j)^\alpha+(t_2-u_k)^\alpha\bigr)\\
	&\le C|t_2-t_1|^\alpha.
\end{aligned}
\]
If one of the points belongs to $K$, use that point instead of the corresponding gap endpoint and omit the corresponding outer term. If both belong to $K$, the estimate follows directly from $f(x)=g(t)$. We finally have
\[
|f(t_1,r)-f(t_2,r)|\le C|t_1-t_2|^\alpha,\qquad \text{for all } t_1,t_2\in [0,1].
\]
The constant $C$ is independent of $r$.

For fixed $t$, the map $r\mapsto f(t,r)$ is $1$-Lipschitz: on each gap $I_j$ its radial derivative has norm at most $1$, while for $t\in K$ it is independent of $r$. Together with the uniform angular H\"older estimate proved above, this gives, in either half-domain, $H_L$ or $H_R$,
\begin{equation}\label{ineq:holderinpolar}
|f(t,r)-f(\widetilde t,\widetilde r)|\le C|t-\widetilde t|^\alpha+|r-\widetilde r|.
\end{equation}

Set $d(x)=\min\{1,|x-a|,|x-b|\}$. Fix $x,y=x+h\in\Omega$ with $|h|<d(x)/2$. If $x$ and $y$ are both in one of $H_L$ and $H_R$, we have
\begin{equation}\label{ineq:polarcoor}
|r(x)-r(y)|\le |x-y|,\qquad |t(x)-t(y)|\le C\frac{|x-y|}{d(x)}.
\end{equation}
So combine \eqref{ineq:holderinpolar} and \eqref{ineq:polarcoor}, and note that $d(x)\le1$ and $|x-y|/d(x)=|h|/d(x)<1/2$, we have
\[
|f(x)-f(y)|\le C\left(\frac{|x-y|}{d(x)}\right)^\alpha+|x-y|\le C\left(\frac{|x-y|}{d(x)}\right)^\alpha.
\]

On the strip $S$, the Lipschitz continuity of $\delta_0$ gives $|f(x)-f(y)|\le C|x-y|$. Hence the same estimate holds for subsegments contained in $S$. If $[x,x+h]$ lies entirely on an interface ($\{x_1=\pm1\}$), then $f$ vanishes along it and the desired estimate is immediate.

Since the definition of $f$ agrees continuously across the interfaces away from $a,b$, we claim this estimate also holds when a subsegment crosses interfaces. Indeed, let $z_0=x,z_1,\dots,z_m=y$ be the ordered points obtained by taking $x+jh/4$, $j=0,\dots,4$, together with all intersection points of $[x,y]$ with the interfaces, omitting repetitions. Then $m\le6$, each subsegment $[z_{i-1},z_i]$ is contained in the closure of one of $H_L$, $S$, and $H_R$, and $|z_i-z_{i-1}|\le |h|/4$. Since $d$ is $1$-Lipschitz, for every $i$ we have
\[
d(z_{i-1})\ge d(x)-|z_{i-1}-x|\ge d(x)-|h|>\frac{d(x)}2,
\qquad
|z_i-z_{i-1}|\le\frac{|h|}{4}<\frac{d(x)}8<\frac{d(z_{i-1})}{2}.
\]
Thus the preceding estimates apply to each subsegment, with interface endpoints included by continuity, and give
\[
|f(z_i)-f(z_{i-1})|
\le C\left(\frac{|z_i-z_{i-1}|}{d(z_{i-1})}\right)^\alpha
\le C d(x)^{-\alpha}|z_i-z_{i-1}|^\alpha.
\]
Summing these inequalities and using $0<\alpha\le1$, we obtain
\[
\begin{aligned}
	|f(x+h)-f(x)|
	&\le C d(x)^{-\alpha}\sum_{i=1}^m|z_i-z_{i-1}|^\alpha\\
	&\le C m^{1-\alpha}d(x)^{-\alpha}\left(\sum_{i=1}^m|z_i-z_{i-1}|\right)^\alpha\\
	&\le C6^{1-\alpha}\left(\frac{|h|}{d(x)}\right)^\alpha
	\le C\left(\frac{|h|}{d(x)}\right)^\alpha.
\end{aligned}
\]

So finally we obtain
\begin{equation}\label{eq:localholder}
	|f(x+h)-f(x)|\le C\left(\frac{|h|}{d(x)}\right)^\alpha,\qquad x,x+h\in\Omega,\quad |h|<d(x)/2.
\end{equation}
For any $s<\alpha$ and any $p>1$ with $s p<2$, using previous inequality, integration first in $y$ gives 
\[
\begin{aligned}
 \int_{\Omega}\frac{|f(y)-f(x)|^p}{|x-y|^{2+sp}}\,dy
 &\le \int_{\Omega} \frac{|x-y|^{\alpha p}}{d(x)^{\alpha p}} \frac{1}{|x-y|^{2+sp}}\, dy\\
 &\le C d(x)^{-\alpha p}\int_0^{d(x)/2}r^{(\alpha-s)p-1}\,dr+C\int_{d(x)/2}^{\infty}r^{-1-sp}\,dr\\
 &\le C d(x)^{-sp},
 \end{aligned}
\]
The right side is integrable in $x$, proving $f\in W^{s,p}$ and, additionally,
\begin{equation}\label{eq:auxsobolev}
 f\in W^{s,2}(\Omega)\qquad\text{for every }1/2<s<\alpha.
\end{equation}

It is also easy to see that $f$ is continuous apart from $a$ and $b$.  
To verify that $f\in BV(\Omega)$ we use the BVL condition (see e.g. \cite[Theorem 5.22]{EG}) which is a direct analogy of ACL condition.  
For each line segment parallel to the axis, we claim that the total variation of $f$ on this segment is bounded by 
$$
C\bigl(\sum_i(\varepsilon_{L_i}+\varepsilon_{R_i})+1+\varepsilon_0\bigr).
$$ 
Indeed, imagine a segment $L_1$ as in Figure~\ref{fig:f-construction}. As $f$ is $1$-Lipschitz on each $U_{L_j}$ or $U_{R_j}$, this segment passes through $S$ in the domain which creates a loop of length at most $C \varepsilon_0$, it passes through some $U_{L_j}$ or $U_{R_j}$ which creates loops of length at most $C \varepsilon_{L_j}$ or 
$C \varepsilon_{R_j}$ and finally it passes through $Z$ given by  \eqref{eq:sourceexception} which means that it travels along the loop $\gamma$ from Figure  \eqref{fig:gamma} twice and the length is at most $C \mathcal{H}^1(\gamma)$. 


We next show that the distributional Jacobian of \(f\) is represented by a strictly positive bounded density. As $\Omega$ is a fractional Sobolev extension domain, we can first extend $f$, then take standard local mollifications $f_k=(f_k^1,f_k^2)=\rho_{1/k}*f$, with $\rho$ a smooth and radial nonnegative cut-off function. $\{f_k\}$ converges to $f$ in $W^{s,p}_{\mathrm{loc}}$ and, by \eqref{eq:auxsobolev}, in $W^{s,2}_{\mathrm{loc}}$ for $1/2<s<\alpha$. Write $J_{f_k}$ for the classical Jacobian determinant of $f_k$. Recall that by \eqref{distrjac} we have 
\begin{equation}\label{eq:jacdef}
	\mathcal{J}_f(\varphi)
	=\lim_{k\to\infty}\int_\Omega J_{f_k}\varphi\,dx,
\end{equation}
for each $\varphi\in C_c^1(\Omega)$, hence also for each $\varphi\in C_c^\infty(\Omega)$. Thus $J_{f_k}\to \mathcal{J}_f$ as distributions.

We claim that
\begin{equation}\label{eq:etaweak}
	f_k^1\partial_1f_k^2\rightharpoonup^* f^1\partial_1f^2,\qquad f_k^1\partial_2f_k^2\rightharpoonup^* f^1\partial_2f^2
	\quad\text{locally as measures on }\Omega.
\end{equation}
Note that $f$ is bounded and continuous outside of $a$ and $b$, and points $a$ and $b$ have zero $\partial_1f^2$ and $\partial_2f^2$ measure by Lemma \ref{zeropoint}, so $f^1\partial_1f^2$ and $f^1\partial_2f^2$ are in fact well-defined measures. 
For any $\psi\in C_c^1(\Omega)$, Fubini's theorem gives, for sufficiently large $k$,
\[
\begin{aligned}
	\int_\Omega \psi f_k^1\partial_1 f_k^2\,dx
	&=\int_\Omega \psi(x)f_k^1(x)\partial_1\left(\int_\Omega f^2(y)\rho_{1/k}(x-y)\, dy\right)\,dx\\
	&=\int_\Omega \psi(x)f_k^1(x)\left(\int_\Omega f^2(y)\partial_1\rho_{1/k}(x-y)\,dy\right)\, dx\\
	&=\int_\Omega \psi(x)f_k^1(x)\left(\int_\Omega \rho_{1/k}(x-y)\,d(\partial_1f^2)(y)\right)\, dx\\
	&=\int_\Omega [\rho_{1/k}*(\psi f_k^1)](y)\,d(\partial_1 f^2)(y).
\end{aligned}
\]
Since $f^1$ is continuous off $\{a,b\}$, $\rho_{1/k}*(\psi f_k^1)$ converges to $\psi f^1$ at every point outside $\{a,b\}$. It is bounded by $\|\psi\|_\infty\|f^1\|_\infty$, with support in a fixed compact subset of $\Omega$. Dominated convergence with respect to $|\partial_1f^2|$ therefore gives
\[
\int_\Omega\psi f_k^1\partial_1f_k^2\,dx
\to\int_\Omega\psi f^1\,d(\partial_1f^2),\qquad \text{as } k\to\infty.
\]
We can get the other part of the claim similarly. This completes the proof of the claim \eqref{eq:etaweak} and hence we have
\begin{equation}\label{eq:jac}
	\begin{aligned}
		\mathcal J_f(\varphi)
		&=\lim_{k\to\infty}\int_\Omega J_{f_k}\varphi\,dx\\
		&=\lim_{k\to\infty}\int_\Omega f_k^1\bigl(\partial_1f_k^2\,\partial_2\varphi-\partial_2f_k^2\,\partial_1\varphi\bigr)\,dx\\
		&=\int_\Omega f^1\partial_2\varphi\,d(\partial_1f^2)-\int_\Omega f^1\partial_1\varphi\,d(\partial_2f^2). 
	\end{aligned}
\end{equation}

For smooth functions expressed in the coordinates \eqref{polar1}, \eqref{polar2}, the chain rule gives, for $r>0$,
\begin{equation}\label{change}
\begin{aligned}
	&\partial_{1}=\cos\theta\,\partial_r-\frac{\sin\theta}{\pi r}\,\partial_t,
	&&\partial_{2}=\sin\theta\,\partial_r+\frac{\cos\theta}{\pi r}\,\partial_t,\qquad \text{on }H_L,\\
	&\partial_{1}=\cos\theta\,\partial_r+\frac{\sin\theta}{\pi r}\,\partial_t,
	&&\partial_{2}=\sin\theta\,\partial_r-\frac{\cos\theta}{\pi r}\,\partial_t,\qquad \text{on }H_R.
\end{aligned}
\end{equation}
Conversely, on $H_L$ and $H_R$,
\begin{equation}\label{change2}
\partial_r=\cos\theta\,\partial_{1}+\sin\theta\,\partial_{2}
\quad \text{ and }\quad \partial_t=
\begin{cases}
	\pi r\bigl(-\sin\theta\,\partial_{1}+\cos\theta\,\partial_{2}\bigr),&\text{on }H_L,\\
	\pi r\bigl(\sin\theta\,\partial_{1}-\cos\theta\,\partial_{2}\bigr),&\text{on }H_R.
\end{cases}
\end{equation}
In both cases, the area element is $dx=\pi r\,dt\,dr.$

Let $f_0$ be $g(t)$ on $H_L,H_R$ and zero on the strip $S$ and interface and note that $f_0$ corresponds to the "singular" part of $f$ where the Cantor function with singular derivative appears.  Obviously \eqref{eq:jac} applies to $f_0$ and we would like to show that $\mathcal{J}_{f_0}=0$. Informal reason for this is the following: We can ignore $S$ as $f_0$ vanishes there so we can imagine that $H_L$ directly touches $H_R$. Then the image of circle $\partial B([0,0],r)$ has left halfcircle in $H_L$ and right halfcircle in $H_R$. Image of each of the halfcircles is just a curve $\gamma$ from Fig. \ref{fig:gamma} (with positive or negative orientation) so we can imagine that we are opening a cavity there with $+$ sign in $D_+$ and $-$ sign in $D_-$ (or vice versa). In both cases the total signed area of the opened cavity is $0$ so the contribution to the distributional Jacobian $\mathcal{J}_{f_0}$ is zero.  

Now let us show this formally. 
For $\psi\in C_c^\infty(\Omega)$, by the definition of the distributional derivative, \eqref{change} and $\partial_t(\sin \theta)=\pi\cos\theta$ (by \eqref{polar1}), on $H_L$,
\begin{equation}\label{eq:polL1}
	\begin{aligned}
	\int_\Omega\psi\,d\bigl(\partial_1(f_0^2\chi_{H_L})\bigr)
	&=-\int_{H_L}f_0^2(x)\,\partial_1\psi(x)\,dx\\
	&=-\int_0^\infty\int_0^1\pi r\cos\theta\,g^2\partial_r\psi\,dt\,dr\\
	&\quad+\int_0^\infty\int_0^1\sin\theta\,g^2\partial_t\psi\,dt\,dr\\
	&=-\int_0^1\pi\cos\theta\,g^2\underbrace{\int_0^\infty\partial_r(r\psi)\,dr}_{=0}\,dt
	+\int_0^\infty\int_0^1\pi\cos\theta\,g^2\psi\,dt\,dr\\
	&\quad+\int_0^\infty\int_0^1g^2\bigl[\partial_t(\psi\sin\theta)-\pi\cos\theta\,\psi\bigr]\,dt\,dr\\
	&=\int_0^\infty\int_0^1\pi\cos\theta\,g^2\psi\,dt\,dr
	+\int_0^\infty\underbrace{\int_0^1 d\bigl(\partial_t(g^2\psi\sin\theta)\bigr)}_{=0}\,dr\\
	&\quad-\int_0^\infty\int_0^1\psi\sin\theta\,d(\partial_tg^2)\,dr
	-\int_0^\infty\int_0^1\pi\cos\theta\,g^2\psi\,dt\,dr\\
	&=-\int_0^\infty\int_0^1\psi|_{H_L}\sin\theta\,d(\partial_tg^2)\,dr.
	\end{aligned}
\end{equation}
Similarly, we get
\begin{equation}\label{eq:polL2}
\int_\Omega\psi\,d\bigl(\partial_2(f_0^2\chi_{H_L})\bigr)
=\int_0^\infty\int_0^1\psi|_{H_L}\cos\theta\,d(\partial_tg^2)\,dr.
\end{equation}
And on $H_R$, we have
\begin{equation}\label{eq:polR1}
	\int_\Omega\psi\,d\bigl(\partial_1(f_0^2\chi_{H_R})\bigr)=\int_0^\infty\int_0^1\psi|_{H_R}\sin\theta\,d(\partial_tg^2)\,dr.
\end{equation}
\begin{equation}\label{eq:polR2}
	\int_\Omega\psi\,d\bigl(\partial_2(f_0^2\chi_{H_R})\bigr)
	=-\int_0^\infty\int_0^1\psi|_{H_R}\cos\theta\,d(\partial_tg^2)\,dr.
\end{equation}
Combining \eqref{eq:jac}, \eqref{eq:polL1}, \eqref{eq:polL2}, \eqref{eq:polR1}, \eqref{eq:polR2}, \eqref{change2}, and by Fubini's theorem, we have
\[
\begin{aligned}
	\mathcal J_{f_0}(\varphi)
	&=\int_\Omega f_0^1\partial_2\varphi\,d(\partial_1f_0^2)-\int_\Omega f_0^1\partial_1\varphi\,d(\partial_2f_0^2)\\
	&=-\int_0^\infty\int_0^1 g^1\left.(\sin\theta\,\partial_2\varphi+\cos\theta\,\partial_1\varphi)\right|_{H_L}\,d(\partial_tg^2)\,dr\\
	&\quad+\int_0^\infty\int_0^1 g^1\left.(\sin\theta\,\partial_2\varphi+\cos\theta\,\partial_1\varphi)\right|_{H_R}\,d(\partial_tg^2)\,dr\\
	&=-\int_0^\infty\int_0^1 g^1\partial_r(\varphi|_{H_L})\,d(\partial_tg^2)\,dr
	+\int_0^\infty\int_0^1 g^1\partial_r(\varphi|_{H_R})\,d(\partial_tg^2)\,dr\\
	&=-\int_0^1 g^1\left(\int_0^\infty\partial_r(\varphi|_{H_L})\,dr\right)\,d(\partial_tg^2)
	+\int_0^1 g^1\left(\int_0^\infty\partial_r(\varphi|_{H_R})\,dr\right)\,d(\partial_tg^2)\\
	&=\int_0^1 g^1\varphi(a)\,d(\partial_tg^2)-\int_0^1 g^1\varphi(b)\,d(\partial_tg^2)\\
	&=(\varphi(a)-\varphi(b))\int_0^1 g^1\,d(\partial_tg^2).
\end{aligned}
\]
As $g^1(t)=-g^1(1-t)$, $g^2(t)=-g^2(1-t)$ for $0<t<1$, we have $\int_0^1 g^1\,d(\partial_tg^2)=0$ - note that this integral corresponds to the fact that the total signed area enclosed by $g$ (or $\gamma$ in Fig. \ref{fig:gamma}) is equal to zero by Green's theorem. So $\mathcal J_{f_0}=0$ as a distribution.

Now let $F_1=f-f_0$. Recall that $f$ is a $1$-Lipschitz (see \eqref{eq:fside}, \eqref{eq:lobeL} and $\varepsilon_{L_j}<2^{-j}\ell_j$) and orientation-preserving homeomorphism on each sector off $Z$, where $Z$ is defined in \eqref{eq:sourceexception}, and $F_1=0$ on $Z$, so $F_1$ is globally $1$-Lipschitz. Moreover, $F_1=0$ on the support of $Df_0$, and $f_0=z_j$ on each selected gap sector and $f_0=0$ on the strip. Hence
\[
 \mathcal J_f=\mathcal J_{f_{0}}+\mathcal J_{F_1}=J_{f-f_0}\mathcal L^2=q\mathcal L^2.
\]
Here $q\in L^\infty(\Omega)$, and $q>0$ almost everywhere. For every $x\in S\cup \bigcup_j (U_{L_j}\cup U_{R_j})$ this $q$ corresponds to the Jacobian of the corresponding "local" diffeomorphism $\delta_{L_j}$, $\delta_{R_j}$, or $\delta_0$ in \eqref{eq:fside} or \eqref{eq:fstrip} and the remaining set $Z$ is of zero measure.  
In particular, $\int_\Omega\varphi\,d\mathcal J_f>0$ for every nonzero nonnegative $\varphi\in C_c^\infty(\Omega)$.

To verify \((INV)\) and establish the failure of nesting, we first compute the degree. Fix a ball $B\subset\subset\Omega$ whose boundary avoids $a,b$. For $y\notin\Gamma$, define $m_B(y)=1$ if its unique actual preimage is in $B$, and $m_B(y)=0$ if it has no such preimage in $B$, and extend $m_B$ by zero on $\Gamma$. We claim that whenever $y\notin\Gamma\cup f(\partial B)$,
\begin{equation}\label{eq:degreeformula}
 \deg(f,B,y)=m_B(y)+\bigl(\chi_B(a)-\chi_B(b)\bigr)w(y).
\end{equation}
Here is a direct proof. The four cases are illustrated in Figures~\ref{fig:degree-only-a}--\ref{fig:degree-neither}.

Fig. \ref{fig:degree-only-a} shows the situation where $B$ contains only $a$. Then on $H_L$, the positively oriented semicircle has $t$ increasing from $0$ to $1$, for $y\in D_+\cup D_-$ 
(in the domain bounded by $\gamma$ in Fig. \ref{fig:gamma}) we have $\deg(f,B,y)=w(y)$. Moreover, there is at most one ordinary preimage $p$ of $y\in\R^2$. If it exists, it lies in a smooth sector $U_{L_j}$ or in the strip $S$, where its local degree is $+1$. These prove \eqref{eq:degreeformula}.

Fig. \ref{fig:degree-only-b} shows the situation where $B$ contains only $b$. Then on $H_R$, the positively oriented right semicircle has $t$ decreasing from $1$ to $0$, so the corresponding winding number inside $\gamma$ is $-w(y)$ and we have $\deg(f,B,y)=-w(y)$, for $y\in D_+\cup D_-$. So we get \eqref{eq:degreeformula} similarly.

Fig. \ref{fig:degree-neither} shows the situation where $B$ does not contain either of $a$ and $b$, then the second term of the right-hand of \eqref{eq:degreeformula} disappears and \eqref{eq:degreeformula} follows easily. 

Fig. \ref{fig:degree-both} shows the situation where $B$ contains both $a$ and $b$. In this case image of $\partial B\cap H_L$ runs through $\gamma$ in the positive direction and image of $\partial B\cap H_R$ runs through $\gamma$ in the negative direction so these contribution cancel each other for $y\in D_+\cup D_-$ so  
 \eqref{eq:degreeformula} follows again. 
 
\begingroup
\tikzset{ball/.style={line width=.8pt,postaction={decorate},decoration={markings,mark=at position .125 with {\arrow{Stealth[length=1.8mm]}},mark=at position .625 with {\arrow{Stealth[length=1.8mm]}}}},interface/.style={densely dashed,line width=.4pt}}

\def\degreeSource#1#2#3{%
	\node at (0,4.65) {$\Omega=(-4,4)^2$};
	\fill[gray!12] (#1,#2) circle[radius=#3];
	\draw[line width=.75pt] (-4,-4) rectangle (4,4);
	\draw[interface] (-1,-4) -- (-1,4);
	\draw[interface] (1,-4) -- (1,4);
	\draw[ball] ({#1+#3},#2) arc[start angle=0,end angle=360,radius=#3];
	\fill (-1,0) circle[radius=1.4pt];
	\fill (1,0) circle[radius=1.4pt];
	\node[below left=3pt] at (-1,0) {$a$};
	\node[below right=3pt] at (1,0) {$b$};
	\node at (#1,{#2+#3+.45}) {$B$};
	\draw[-{Stealth[length=2.2mm]},line width=.8pt] (4.55,0) -- node[above] {$f$} (6,0);
	\node at (11,4.65) {$f(B)$};
}

\def\degreeTarget#1{%
	\draw[#1,line width=.65pt] (-2,0) -- (2,0);
	\draw[#1,line width=.75pt] (-3,0) circle[radius=1];
	\draw[#1,line width=.75pt] (3,0) circle[radius=1];
	\fill[#1] (0,0) circle[radius=1.1pt];
	\node[#1,above=3pt] at (0,0) {$(0,0)$};
	\node at (-3,0) {$D_+$};
	\node at (3,0) {$D_-$};
}

\def\degreeLobe#1#2#3#4#5{%
	\path[fill=gray!25,draw=black,line width=.55pt] plot[domain=0:1,samples=51,variable=\t] ({#1+#3*sin(180*\t)*cos(#4+#5*\t)},{#2+#3*sin(180*\t)*sin(#4+#5*\t)}) -- cycle;
}

\def\degreeLeft{%
	\degreeLobe{-3+cos(45)}{sin(45)}{.65}{67.5}{22}
	\degreeLobe{-4}{0}{.75}{202.5}{22}
	\degreeLobe{-3+cos(315)}{sin(315)}{.55}{337.5}{22}
	\degreeLobe{3+cos(135)}{sin(135)}{.65}{157.5}{22}
	\degreeLobe{4}{0}{.75}{22.5}{22}
	\degreeLobe{3+cos(225)}{sin(225)}{.55}{247.5}{22}
	\degreeLobe{-1.5}{0}{.45}{112.5}{22}
	\degreeLobe{1.5}{0}{.45}{112.5}{22}
}

\def\degreeRight{%
	\degreeLobe{-3+cos(45)}{sin(45)}{.65}{22.5}{-22}
	\degreeLobe{-4}{0}{.75}{157.5}{-22}
	\degreeLobe{-3+cos(315)}{sin(315)}{.55}{292.5}{-22}
	\degreeLobe{3+cos(135)}{sin(135)}{.65}{112.5}{-22}
	\degreeLobe{4}{0}{.75}{-22.5}{-22}
	\degreeLobe{3+cos(225)}{sin(225)}{.55}{202.5}{-22}
	\degreeLobe{-1.5}{0}{.45}{67.5}{-22}
	\degreeLobe{1.5}{0}{.45}{67.5}{-22}
}

\def\degreeStrip#1#2#3#4#5#6{%
	\path[fill=#6,draw=black,line width=.55pt] plot[domain=#4:#5,samples=101,variable=\t] ({.35*(4+#2+#3*sin(\t))*sin(90*(1-#1-#3*cos(\t)))*cos(255+15*(1-#1-#3*cos(\t)))},{.35*(4+#2+#3*sin(\t))*sin(90*(1-#1-#3*cos(\t)))*sin(255+15*(1-#1-#3*cos(\t)))}) -- cycle;
}

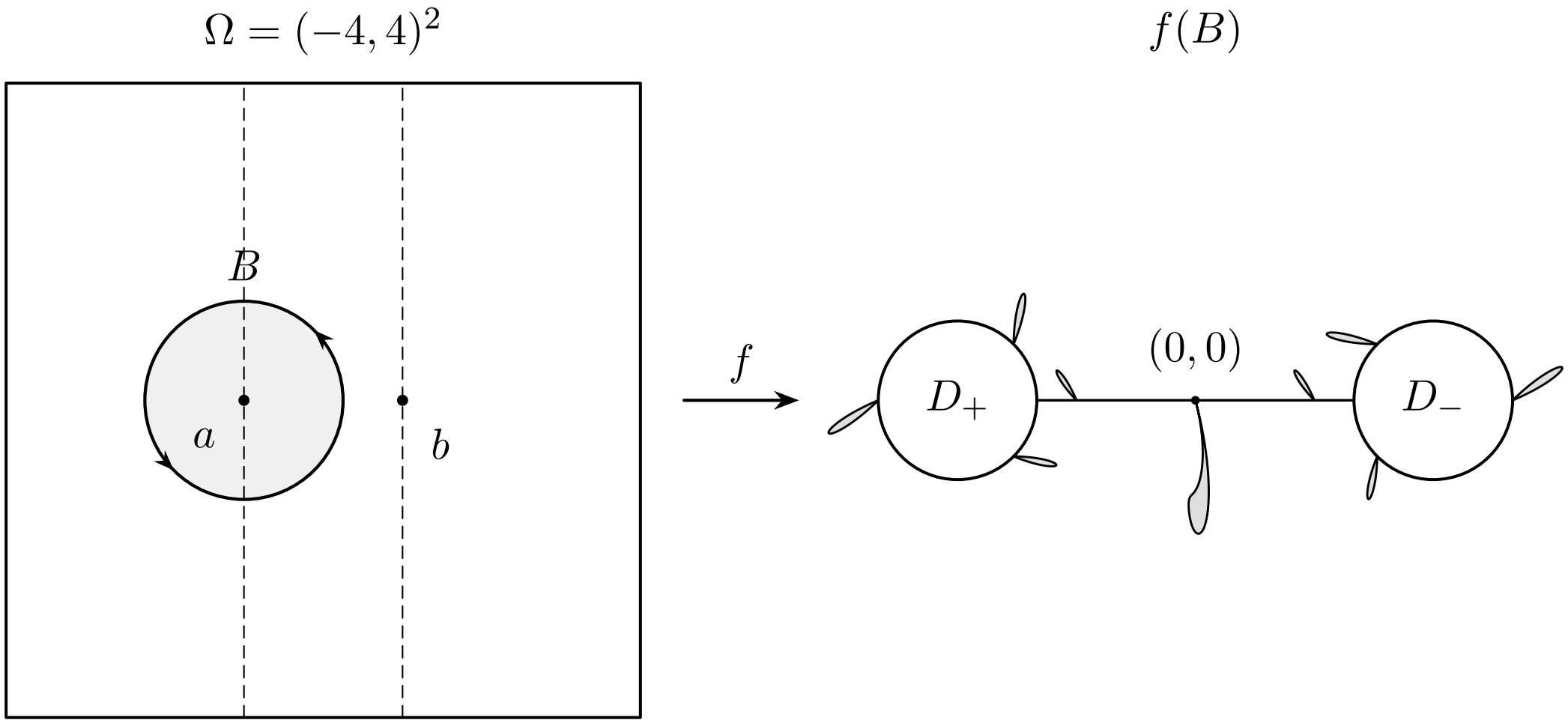
\begin{figure}[htbp]
	\centering
	\begin{tikzpicture}[x=.7cm,y=.7cm,font=\small,line cap=round,line join=round]
		\degreeSource{-1}{0}{1.25}
		\begin{scope}[shift={(11,0)}]
			\degreeLeft
			\degreeStrip{-1}{0}{1.25}{-90}{90}{gray!25}
			\degreeTarget{black}
		\end{scope}
	\end{tikzpicture}
	\caption{$a\in B$, $b\notin B$.}
	\label{fig:degree-only-a}
\end{figure}

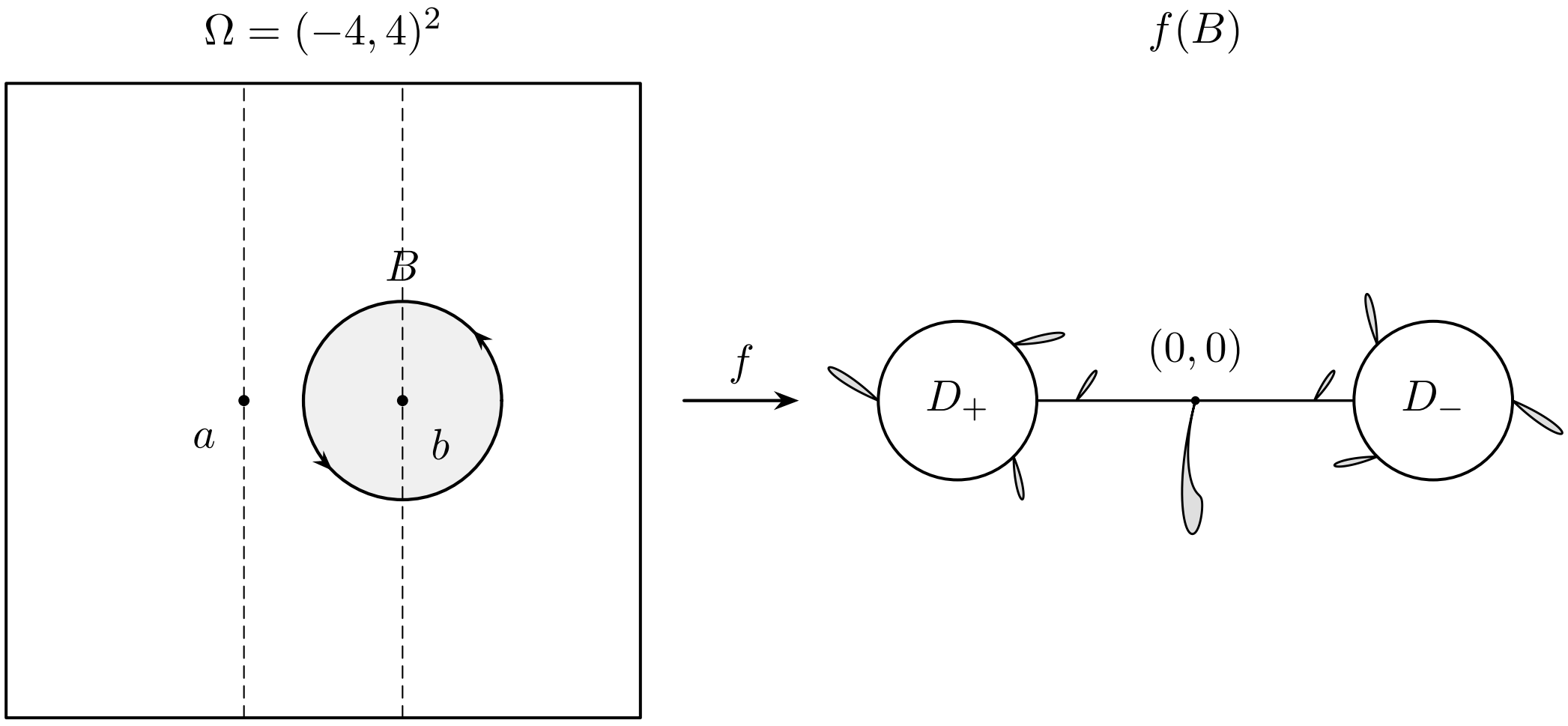
\begin{figure}[htbp]
	\centering
	\begin{tikzpicture}[x=.7cm,y=.7cm,font=\small,line cap=round,line join=round]
		\degreeSource{1}{0}{1.25}
		\begin{scope}[shift={(11,0)}]
			\degreeRight
			\degreeStrip{1}{0}{1.25}{90}{270}{gray!25}
			\degreeTarget{black}
		\end{scope}
	\end{tikzpicture}
	\caption{$a\notin B$, $b\in B$.}
	\label{fig:degree-only-b}
\end{figure}

\begin{figure}[htbp]
	\centering
	\begin{tikzpicture}[x=.7cm,y=.7cm,font=\small,line cap=round,line join=round]
		\degreeSource{0}{0}{2}
		\begin{scope}[shift={(11,0)}]
			\degreeLeft
			\degreeRight
			\degreeStrip{0}{0}{2}{60}{120}{gray!25}
			\degreeStrip{0}{0}{2}{240}{300}{white}
			\degreeTarget{black}
		\end{scope}
	\end{tikzpicture}
	\caption{$a,b\in B$.}
	\label{fig:degree-both}
\end{figure}
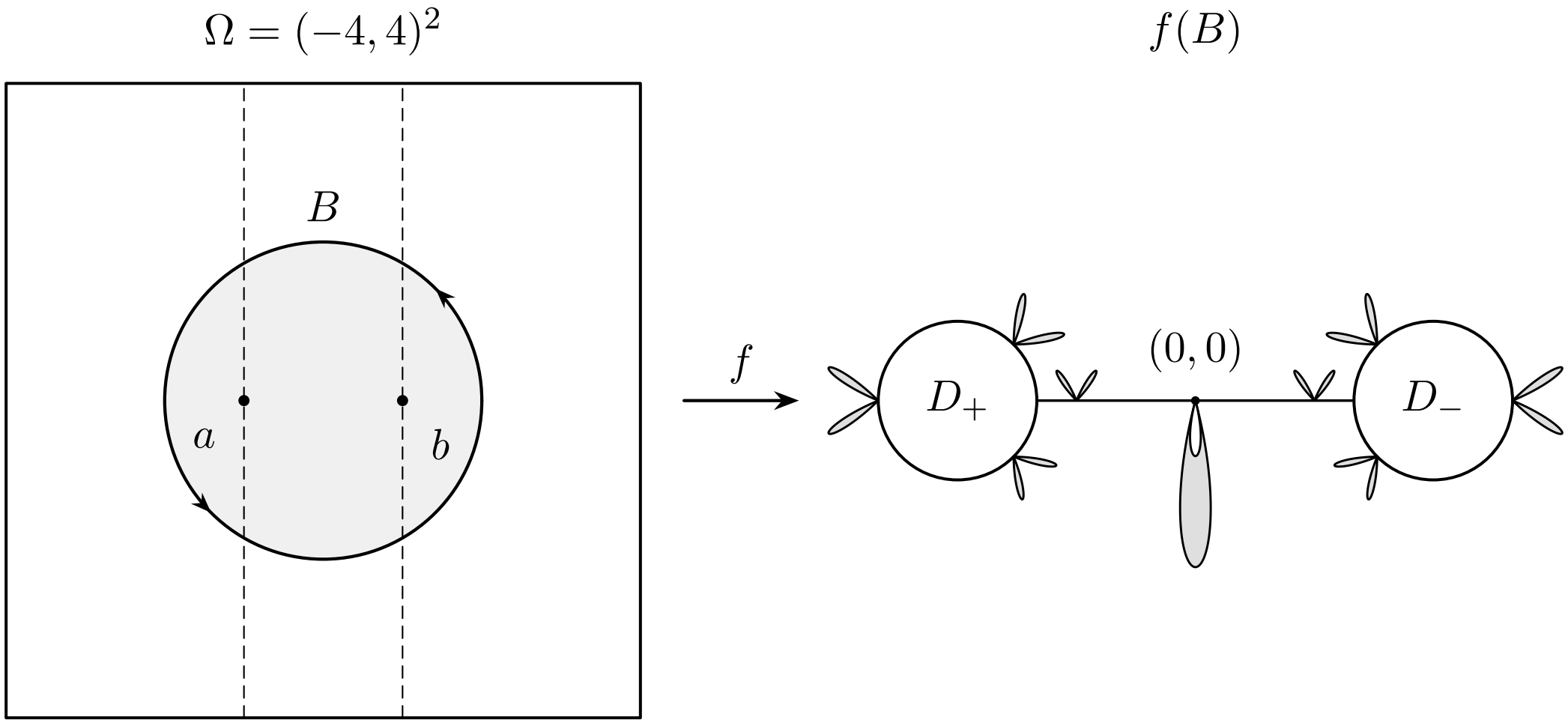

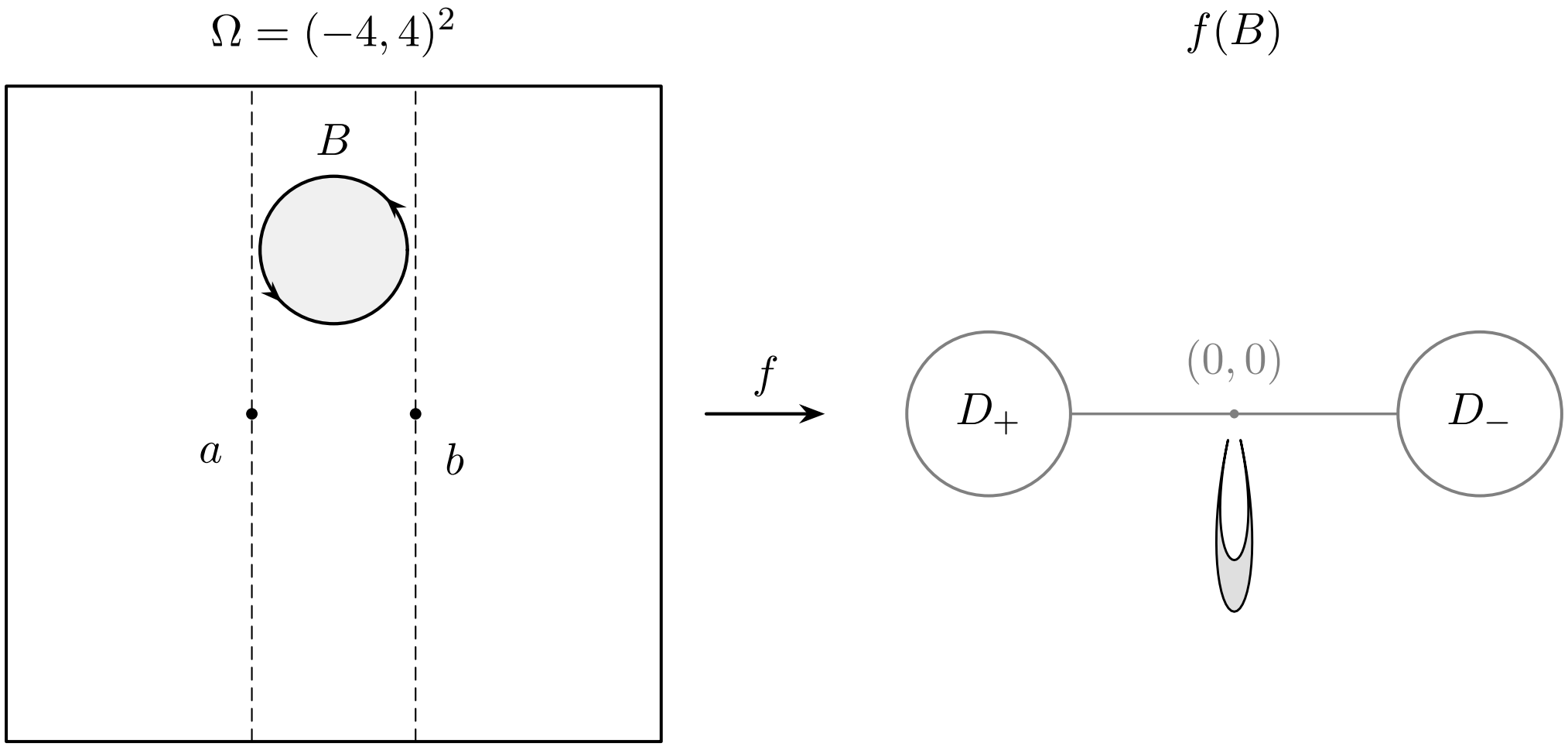
\begin{figure}[htbp]
	\centering
	\begin{tikzpicture}[x=.7cm,y=.7cm,font=\small,line cap=round,line join=round]
		\degreeSource{0}{2}{.9}
		\begin{scope}[shift={(11,0)}]
			\degreeStrip{0}{2}{.9}{0}{360}{gray!25}
			\degreeTarget{gray}
		\end{scope}
	\end{tikzpicture}
	\caption{$a,b\notin B$.}
	\label{fig:degree-neither}
\end{figure}
\endgroup

We now verify \((INV)\). For every $x\in\Omega\setminus Z$, the target $f(x)$ belongs to one of the small domains bounded by a loop, and hence $w(f(x))=0$. It has the unique preimage $x$, where the local determinant is positive. If $x\notin\partial B$, uniqueness also gives $f(x)\notin f(\partial B)$. Therefore \eqref{eq:degreeformula} implies
\begin{equation}\label{eq:invverified}
 \deg(f,B,f(x))=\chi_B(x)
 \qquad(x\in\Omega\setminus(Z\cup\partial B)).
\end{equation}
The source exception $Z$ has area zero. This proves the interior and exterior conditions for every required ball. 

Since $\Gamma\cup f(\partial B)$ has area zero, integrating \eqref{eq:degreeformula} also gives
\[
\int_{\R^2}\deg(f,B,y)\,dy=\int_{\R^2}m_B(y)\,dy+\bigl(\chi_B(a)-\chi_B(b)\bigr)(|D_+|-|D_-|)=\int_{\R^2}m_B(y)\,dy\ge0,
\]
which proves (v).

Finally, we show that the associated topological images need not be nested. Take $B_1=B(a,1/4)$ and $B_2=B(a,5/2)$. These have the required containment and avoid the two points on their boundaries. No actual value of $f$ lies in $D_+\cup D_-$. Hence \eqref{eq:degreeformula} gives
\[
 \deg(f,B_1,y)=1\ (y\in D_+),\qquad
 \deg(f,B_1,y)=-1\ (y\in D_-),
\]
whereas
\[
 \deg(f,B_2,y)=0\qquad(y\in D_+\cup D_-).
\]
The two disks are also disjoint from both boundary images. Consequently
\[
 D_+\cup D_-\subset\operatorname{im}_T(f,B_1)\setminus\operatorname{im}_T(f,B_2).
\]
This proves failure of nesting. Moreover, the left semicircle of each $\partial B_i$, together with $C(K)=[0,1]$, gives $\Gamma\subset f(\partial B_i)$ for $i=1,2$. Hence \eqref{eq:degreeformula} also proves the asserted ranges of the degree away from the boundary images.

\end{proof}

\begin{remark}
		The construction can also be modified so that the degree on $B_1$ takes precisely the values $\{-2,0,1,2\}$, while the mapping still satisfies $(INV)$. Replace $\gamma$ by the concatenation $\widetilde\gamma=\gamma*\gamma$, which traverses the original loop twice. Then
		\[
		\operatorname{wind}(\widetilde\gamma,y)=2\bigl(\chi_{D_+}(y)-\chi_{D_-}(y)\bigr),\qquad y\notin\Gamma,
		\]
		and its total signed area remains zero. Use the same Cantor function, attach a separate pair of lobes to each complementary interval, and retain the strip lobe $L_0$. Since at most eight lobes now share a base point, choose $0<w_0<\pi/8$ and shrink their amplitudes as necessary to keep their interiors pairwise disjoint and disjoint from $\overline D_+\cup\overline D_-\cup\Gamma$.
		
		For the resulting mapping $\widetilde f$, the degree formula becomes
		\[
		\deg(\widetilde f,B,y)=\widetilde m_B(y)+2\bigl(\chi_B(a)-\chi_B(b)\bigr)\bigl(\chi_{D_+}(y)-\chi_{D_-}(y)\bigr),\qquad y\notin\Gamma\cup\widetilde f(\partial B),
		\]
		where $\widetilde m_B(y)$ records whether the unique actual preimage of $y$ lies in $B$. On $D_+\cup D_-$ there are no actual preimages, whereas on every lobe the winding contribution vanishes. Consequently, the degree on $B_1$ takes precisely the values $\{-2,0,1,2\}$, and the degree on $B_2$ takes only the values $\{0,1\}$ away from its boundary image.
		
		Moreover,
		\[
		\deg(\widetilde f,B,\widetilde f(x))=\chi_B(x)\qquad\text{for almost every }x\in\Omega,
		\]
		for every relatively compact ball whose boundary avoids $a,b$, so the same verification of $(INV)$ applies. The regularity, the strictly positive bounded Jacobian density, and the failure of nesting are preserved.
\end{remark}

\section{Existence of minimizers}\label{minimizers}

We apply the results of the preceding chapters to the existence of minimizers following M\"uller and Spector \cite[Theorem~5.1]{MS}.

Let $\Omega\subset\mathbb{R}^n$ be a bounded Lipschitz domain, and assume
\[
n\geq2,\qquad \frac{n-1}n<s<1,\qquad n\leq p<\infty,\qquad sp>n-1.
\]
Since $sp>1$, the fractional Sobolev trace operator $\operatorname{Tr}:W^{s,p}(\Omega)\to W^{s-1/p,p}(\partial\Omega)$ is bounded (see e.g. \cite{Ma}). Fix $g\in W^{s,p}(\Omega,\mathbb{R}^n)$. For a mapping $f\in W^{s,p}(\Omega, \mathbb R^n)$ with distributional Jacobian $\mathcal{J}_f\geq0$, let $h_f$ be the density of the absolutely continuous part of $\mathcal{J}_f$. Set
\[
\mathcal{A}_g=\left\{f\in W^{s,p}(\Omega,\mathbb{R}^n):\ \operatorname{Tr}f=\operatorname{Tr}g,\ f\text{ satisfies }(INV_D),\ \mathcal{J}_f\geq0\right\}.
\]
We first establish the change-of-variables formula needed below.

\begin{lemma}\label{var:changeofvariables}
Let $\Omega\subset\mathbb{R}^n$ be a bounded Lipschitz domain, and assume
$n\geq2$, $\frac{n-1}n<s<1$, $n\leq p<\infty$ and $sp>n-1.$ 
Let $f\in W^{s,p}(\Omega,\mathbb R^n)$ satisfy $(INV_D)$ and $\mathcal{J}_f\geq0$. Then for every Borel set $A\subset\Omega$
\begin{equation}\label{var:allsets}
|f(A\setminus N_f)|=\int_A h_f\,dx,
\end{equation}
where $N_f\subset\Omega$ is the Borel null set such that $f$ satisfies the Lusin $(N)$ condition on $\Omega\setminus N_f$. Moreover, for every nonnegative Borel function $\psi:\mathbb{R}^n\to[0,\infty)$,
\begin{equation}\label{var:weighted}
\int_\Omega\psi(f(x))h_f(x)\,dx=\int_{f(\Omega\setminus N_f)}\psi(y)\,dy,
\end{equation}
whenever either integral exists. If $h_f>0$ a.e., $N_f$ can be chosen so that $f|_{\Omega\setminus N_f}$ is also injective.
\end{lemma}

\begin{proof}
By Theorem \ref{injective}, there is a Borel null set $E_f\subset\mathbb{R}^n$ outside which each point has at most one preimage. Choose $N_f$ as in Theorem \ref{ttt}, enlarging it to a Borel null set if necessary. For Borel sets $A\subset\Omega$, set $\nu(A)=|f(A\setminus N_f)|$. These images are analytic and hence Lebesgue measurable; see \cite[Proposition~14.4 and Theorem~21.10]{Ke}. Images of disjoint sets intersect only in $E_f$, so $\nu$ is a Borel measure.

By Theorem \ref{ttt},
\[
\nu(Q)=\int_Q h_f\,dx\qquad\text{for every good cuboid }Q\subset\subset\Omega.
\]
In particular, $\nu$ is locally finite. The good cuboids compactly contained in $\Omega$ form a basis for its topology. Every nonempty finite intersection of these cuboids is again a good cuboid. Since $\nu$ and $h_f\,\mathcal{L}^n$ agree on this basis, uniqueness of locally finite measures gives \eqref{var:allsets} for every Borel set $A\subset\Omega$.

For a Borel set $D\subset\mathbb R^n$ we clearly have
\[
f(f^{-1}(D)\setminus N_f)=f(\Omega\setminus N_f)\cap D.
\]
Applying \eqref{var:allsets} to \(A=f^{-1}(D)\) we obtain
\[
\int_{\Omega}\chi_{f^{-1}(D)}h_f\,dx=\int_{f(\Omega\setminus N_f)}\chi_D\,dy.
\]
Approximation by simple functions proves \eqref{var:weighted}.

Finally, if $h_f>0$ a.e., \eqref{var:allsets} gives
\[
\int_{f^{-1}(E_f)}h_f\,dx=|f(f^{-1}(E_f)\setminus N_f)|\leq|E_f|=0.
\]
Thus $|f^{-1}(E_f)|=0$. Enlarging $N_f$ by this preimage makes $f|_{\Omega\setminus N_f}$ injective and preserves both formulae by the Lusin $(N)$ condition.
\end{proof}

Set $U_f=f(\Omega\setminus N_f)$, with $N_f$ as in Lemma~\ref{var:changeofvariables}. As $f$ satisfies the Lusin $(N)$ condition on $\Omega\setminus N_f$, $U_f$ is well defined up to a Lebesgue null set.

\begin{lemma}\label{var:jacobianlimit}
Let $\Omega\subset\mathbb{R}^n$ be a bounded Lipschitz domain, and assume
$n\geq2$, $\frac{n-1}n<s<1$, $n\leq p<\infty$ and $sp>n-1.$ 
Let $f_j\rightharpoonup f$ in $W^{s,p}(\Omega,\mathbb{R}^n)$, and suppose that each $f_j$ satisfies $(INV_D)$ and $\mathcal{J}_{f_j}\geq0$. Assume that
\[
h_{f_j}\rightharpoonup\theta\quad\text{in }L^1(\Omega),\qquad\chi_{U_{f_j}}\to\chi_V\quad\text{in }L^1_{\mathrm{loc}}(\mathbb{R}^n),
\]
where $\theta\in L^1(\Omega)$ satisfies $\theta>0$ a.e. and $V\subset\mathbb{R}^n$ is Borel. Then $f$ satisfies $(INV_D)$, $\mathcal{J}_f\geq0$, and
\[
\chi_V=\chi_{U_f}\quad\text{a.e.},\qquad\theta=h_f\quad\text{a.e.}
\]
\end{lemma}

\begin{proof}
 By Lemma \ref{le:stability}, $f$ satisfies $(INV_D)$. By our assumptions we know that $W^{s,p}$ is compactly contained in $W^{1-1/n,n}$ (see \cite[Theorem~1.1]{DPLSV}) and hence by \cite[Theorem~3]{BN}, $\mathcal{J}_{f_j}\to\mathcal{J}_f$ in $\mathcal{D}'(\Omega)$. The limit is a nonnegative Radon measure, since $\mathcal{J}_{f_j}\geq0$. By the compact embedding of $W^{s,p}(\Omega,\mathbb R^n)$ in $L^p(\Omega,\mathbb R^n)$, passing to a subsequence, we may assume that $f_j\to f$ a.e.

By \eqref{var:weighted}, for every $0\leq\psi\in C_c(\mathbb{R}^n)$,
\begin{equation}\label{var:sequencechange}
\int_\Omega\psi(f_j(x))h_{f_j}(x)\,dx=\int_{\mathbb{R}^n}\psi(y)\chi_{U_{f_j}}(y)\,dy.
\end{equation}
By the Dunford--Pettis criterion, $\{h_{f_j}\}$ is bounded in $L^1(\Omega)$ and uniformly integrable. Given $\varepsilon>0$, Egorov's theorem allows us to choose a measurable set $E\subset\Omega$ such that $\sup_j\int_E h_{f_j}\,dx<\varepsilon$ and $\psi(f_j)\to\psi(f)$ uniformly on $\Omega\setminus E$. Splitting the integral over $E$ and its complement therefore gives
\[
\limsup_{j\to\infty}\left|\int_\Omega\bigl(\psi(f_j)-\psi(f)\bigr)h_{f_j}\,dx\right|\leq2\|\psi\|_\infty\varepsilon.
\]
Let $\varepsilon\to0$, then $\int_\Omega(\psi(f_j)-\psi(f))h_{f_j}\,dx\to0$. Since $\psi(f)\in L^\infty(\Omega)$, the weak convergence $h_{f_j}\rightharpoonup\theta$ gives $\int_\Omega\psi(f)h_{f_j}\,dx\to\int_\Omega\psi(f)\theta\,dx$. Thus
\[
\begin{aligned}
	\int_\Omega\psi(f_j)h_{f_j}\,dx
	&=\int_\Omega\bigl(\psi(f_j)-\psi(f)\bigr)h_{f_j}\,dx+\int_\Omega\psi(f)h_{f_j}\,dx\\
	&\to\int_\Omega\psi(f)\theta\,dx.
\end{aligned}
\]
On the other hand, since $\chi_{U_{f_j}}\to\chi_V$ in $L^1_{\mathrm{loc}}(\mathbb{R}^n)$,
\[
\int_{\mathbb{R}^n}\psi(y)\chi_{U_{f_j}}(y)\,dy\to\int_{\mathbb{R}^n}\psi(y)\chi_V(y)\,dy.
\]
So we conclude using \eqref{var:sequencechange} and limits above that
\begin{equation}\label{var:pushforward}
	\int_\Omega\psi(f(x))\theta(x)\,dx=\int_{\mathbb{R}^n}\psi(y)\chi_V(y)\,dy.
\end{equation}

Equation~\eqref{var:pushforward} is satisfied for all nonnegative continuous $\psi$ with compact support and hence, by approximation using monotone convergence, for all nonnegative Borel measurable $\psi$.

We now show that $h_f>0$ a.e. Choose Borel representatives of $\theta$ and $h_f$, and put $A=\{h_f=0\}$. By \eqref{var:allsets}, $f(A\setminus N_f)$ is a null set. Given $\varepsilon>0$, take an open set $D\supset f(A\setminus N_f)$ with $|D|<\varepsilon$. Using $\psi=\chi_D$ in \eqref{var:pushforward}, we get
\[
\int_A\theta\,dx\leq\int_{f^{-1}(D)}\theta\,dx=|V\cap D|<\varepsilon.
\]
Thus $|A|=0$, because $\theta>0$ a.e. and $\varepsilon$ is arbitrary.

By Lemma~\ref{var:changeofvariables}, enlarge $N_f$ so that $f$ is injective and $\theta,h_f$ are positive and finite on $\Omega\setminus N_f$. Write $f^{-1}:U_f\to\Omega\setminus N_f$ for the inverse. Applying \eqref{var:weighted} to \eqref{var:pushforward}, we obtain for all Borel measurable $\psi$
\[
\begin{aligned}
\int_{\mathbb{R}^n}\psi(y)\chi_V(y)\,dy&=\int_{\Omega\setminus N_f}\psi(f(x))\frac{\theta(x)}{h_f(x)}h_f(x)\,dx\\
&=\int_{U_f}\psi(y)\frac{\theta(f^{-1}(y))}{h_f(f^{-1}(y))}\,dy.
\end{aligned}
\]
Hence
\[
\chi_V(y)=\frac{\theta(f^{-1}(y))}{h_f(f^{-1}(y))}\chi_{U_f}(y)\qquad\text{for a.e. }y\in \mathbb R^n.
\]
Therefore the fact that $\theta>0$ a.e. implies that $\theta=h_f$ a.e., and $\chi_V=\chi_{U_f}$ a.e.
\end{proof}
\begin{definition}
	Let $E\subset\mathbb R^n$ be measurable. We say that $E$ has finite perimeter if its characteristic function $\chi_E$ is of bounded variation and we write
	\[
	\operatorname{Per}(E):=\|D{\chi_E}\|_{\mathcal M(\mathbb R^n)}=\sup\{\int_E \operatorname{div} w \, dy:w\in C_0^1(\mathbb R^n,\mathbb R^n),|w|\le 1\}.
	\]
\end{definition}

The proposition below follows from standard compactness and lower semicontinuity results for $BV$ functions, which can be found in \cite{EG}.

\begin{prop}\label{var:perimetercompactness}
	Suppose that $U_j\subset\mathbb{R}^n$ satisfies
	\[
	\sup_j\operatorname{Per}(U_j)<\infty.
	\]
	Then there exists a measurable set $V\subset\mathbb{R}^n$, possibly empty, with finite perimeter such that, passing to a subsequence,
	\[
	\chi_{U_j}\to\chi_V\qquad\text{in }L^1_{\mathrm{loc}}(\mathbb{R}^n).
	\]
	Moreover,
	\[
	\operatorname{Per}(V)\leq\liminf_{j\to\infty}\operatorname{Per}(U_j).
	\]
\end{prop}

\begin{thm}\label{var:existence}
Let $\Omega\subset\mathbb{R}^n$ be a bounded Lipschitz domain, and assume
$n\geq2$, $\frac{n-1}n<s<1$, $n\leq p<\infty$ and $sp>n-1.$ 
Let $\lambda>0$, and let $\varphi:(0,\infty)\to[0,\infty)$ satisfy
\begin{equation}\label{var:growth}
\lim_{t\to 0^+}\varphi(t)=+\infty,\qquad\lim_{t\to\infty}\frac{\varphi(t)}{t}=+\infty.
\end{equation}
Let $W:\Omega\times\mathbb{R}^n\times(0,\infty)\to[0,\infty)$ be measurable in $x$ for each $(y,t)$ and continuous in $(y,t)$ for a.e. $x$. Assume that $W(x,y,\cdot)$ is convex and $W(x,y,t)\geq\varphi(t)$ for a.e. $x\in\Omega$ and all $y\in\mathbb{R}^n$, $t>0$.

Define the energy $E:\mathcal{A}_g\to[0,+\infty]$ by
\begin{equation}\label{var:energy}
E(f)=[f]_{W^{s,p}(\Omega)}^p+\int_\Omega W(x,f(x),h_f(x))\,dx+\lambda\operatorname{Per}(U_f),\qquad f\in\mathcal{A}_g,
\end{equation}
where $U_f=f(\Omega\setminus N_f)$, with $N_f$ as in Lemma~\ref{var:changeofvariables}. 
We set $E(f)=+\infty$ if $h_f$ is not positive a.e. or if any term is infinite.

If $E(f_0)<\infty$ for some $f_0\in\mathcal{A}_g$, then $E$ attains its infimum on $\mathcal{A}_g$.
\end{thm}

\begin{proof}
Let $\{f_j\}\subset\mathcal{A}_g$ be a minimizing sequence with bounded energy. The fractional Poincar\'e inequality for functions with zero trace gives
\[
\|f_j-g\|_{L^p(\Omega)}\leq C[f_j-g]_{W^{s,p}(\Omega)}.
\]
Thus $\{f_j\}$ is bounded in $W^{s,p}(\Omega,\mathbb{R}^n)$. Passing to a subsequence, we may assume that
\[
f_j\rightharpoonup f\quad\text{in }W^{s,p}(\Omega,\mathbb{R}^n),\qquad f_j\to f\quad\text{in }L^p(\Omega,\mathbb{R}^n)\text{ and a.e.}
\]
Bounded linearity of the trace operator gives $\operatorname{Tr}f=\operatorname{Tr}g$.

The growth condition at infinity in \eqref{var:growth} implies that $\{h_{f_j}\}$ is bounded and uniformly integrable in $L^1(\Omega)$. By the Dunford--Pettis theorem, a further subsequence satisfies $h_{f_j}\rightharpoonup\theta$ in $L^1(\Omega)$, with $\theta\geq0$.

We show that $\theta>0$ a.e., as in \cite[Theorem~5.1]{MS}. Suppose that $A=\{\theta=0\}$ has positive measure. Since $h_{f_j}\geq0$ and $h_{f_j}\rightharpoonup\theta$ in $L^1(\Omega)$,
\[
\int_A h_{f_j}\,dx\longrightarrow\int_A\theta\,dx=0.
\]
Passing to a further subsequence, $h_{f_j}\to0$ a.e. on $A$. Now \eqref{var:growth} implies $W(x,f_j(x),h_{f_j}(x))\to+\infty$ for a.e. $x\in A$. Therefore $\theta>0$ a.e.

By the perimeter bound and Proposition~\ref{var:perimetercompactness}, after passing to a further subsequence,
\[
\chi_{U_{f_j}}\to\chi_V\quad\text{in }L^1_{\mathrm{loc}}(\mathbb{R}^n)
\]
for a Borel set $V\subset\mathbb{R}^n$. Lemma~\ref{var:jacobianlimit} gives $f\in\mathcal{A}_g$, $\theta=h_f$ a.e., and $\chi_V=\chi_{U_f}$ a.e. In particular, $h_{f_j}\rightharpoonup h_f$ in $L^1(\Omega)$.

Using $f_j\to f$ a.e., $h_{f_j}\rightharpoonup h_f$ in $L^1(\Omega)$, $h_f>0$ a.e. and the convexity of $W$, the lower semicontinuity theorem of Ball, Currie and Olver \cite[Theorem~5.4]{BCO} yields
\begin{equation}\label{var:volumetriclsc}
\int_\Omega W(x,f(x),h_f(x))\,dx\leq\liminf_{j\to\infty}\int_\Omega W(x,f_j(x),h_{f_j}(x))\,dx.
\end{equation}
Finally, by the weak lower semicontinuity of the fractional seminorm and Proposition~\ref{var:perimetercompactness},
\[
[f]_{W^{s,p}(\Omega)}^p\leq\liminf_{j\to\infty}[f_j]_{W^{s,p}(\Omega)}^p,\qquad\operatorname{Per}(U_f)\leq\liminf_{j\to\infty}\operatorname{Per}(U_{f_j}).
\]
Together with \eqref{var:volumetriclsc}, these inequalities imply $E(f)\leq\liminf_{j\to\infty} E(f_j)=\inf_{\mathcal{A}_g}E$. Hence $f$ is a minimizer.
\end{proof}

\noindent
{\bf Acknowledgement: } The authors used ChatGPT (OpenAI) to explore proof strategies in some cases, namely in the proof of Theorem \ref{estdegree} and in Section \ref{counterexample} and Section \ref{minimizers}, and to improve the exposition. The authors take full responsibility for all statements and arguments presented in this paper.

\end{document}